\documentclass{article}

\usepackage{amsmath}
\usepackage{amsfonts, amscd}
\usepackage{amssymb}
\usepackage{amsthm}
\usepackage{color}

\begin{document}

\newfont{\cyr}{wncyr10 scaled\magstep1}
\newcommand{\sh}{{\cyr\char '130}}
\newcommand{\sha}{\mbox{\sh}}

\newtheorem{Theorem}{Theorem}[section]
\newtheorem{Conjecture}[Theorem]{Conjecture}
\newtheorem{Proposition}[Theorem]{Proposition}
\newtheorem{Lemma}[Theorem]{Lemma}
\newtheorem{Corollary}[Theorem]{Corollary}
\newtheorem{Remark}[Theorem]{Remark}
\newtheorem{Example}[Theorem]{Example}

\newcommand{\ord}{\mathop{\rm ord}\nolimits}
\newcommand{\ddiv}{\mathop{\rm div}\nolimits}

\newcommand{\mm}{\mathop{\rm mod}\nolimits}
\newcommand{\Spec}{\mathop{\rm Spec}\nolimits}
\newcommand{\Aut}{\mathop{\rm Aut}\nolimits}
\newcommand{\gr}{\mathop{\rm gr}\nolimits}
\newcommand{\tr}{\mathop{\rm tr}\nolimits} 
\newcommand{\Cor}{\mathop{\rm Cor}\nolimits}
\newcommand{\Coker}{\mathop{\rm Coker}\nolimits}
\newcommand{\Image}{\mathop{\rm Image}\nolimits}
\newcommand{\tors}{\mathop{\rm tors}\nolimits}
\newcommand{\Res}{\mathop{\rm Res}\nolimits}
\newcommand{\Gal}{\mathop{\rm Gal}\nolimits}
\newcommand{\Div}{\mathop{\rm Div}\nolimits}
\newcommand{\Tor}{\mathop{\rm Tor}\nolimits}
\newcommand{\Fitt}{\mathop{\rm Fitt}\nolimits}
\newcommand{\Ann}{\mathop{\rm Ann}\nolimits}
\newcommand{\length}{\mathop{\rm length}\nolimits}
\newcommand{\Cl}{\mathop{\rm Cl}\nolimits}
\newcommand{\ii}{\mathop{\rm Image}\nolimits}
\newcommand{\re}{\mathop{\rm Re}\nolimits}
\newcommand{\Sel}{\mathop{\rm Sel}\nolimits}
\newcommand{\KS}{\mathop{\rm KS}\nolimits}
\newcommand{\KSG}{\mathop{\rm KSG}\nolimits}
\newcommand{\SSys}{\mathop{\rm SS}\nolimits}
\newcommand{\gen}{\mathop{\rm gen}\nolimits}
\newcommand{\Frob}{\mathop{\rm Frob}\nolimits}
\newcommand{\cc}{\mathop{\rm char}\nolimits}
\newcommand{\Gel}{\mathop{\mathfrak l}\nolimits}
\newcommand{\Gp}{\mathop{\mathfrak p}\nolimits}
\newcommand{\GO}{\mathop{\mathfrak O}\nolimits}
\newcommand{\GA}{\mathop{\mathfrak A}\nolimits}
\newcommand{\GB}{\mathop{\mathfrak B}\nolimits}
\newcommand{\GH}{\mathop{\mathfrak H}\nolimits}
\newcommand{\GW}{\mathop{\mathfrak W}\nolimits}
\newcommand{\GX}{\mathop{\mathfrak X}\nolimits}
\newcommand{\ZZ}{\mathop{\mathbb Z}\nolimits}
\newcommand{\QQ}{\mathop{\mathbb Q}\nolimits}
\newcommand{\RR}{\mathop{\mathbb R}\nolimits}
\newcommand{\FF}{\mathop{\mathbb F}\nolimits}
\newcommand{\OO}{\mathop{\mathcal O}\nolimits}
\newcommand{\Tam}{\mathop{\rm Tam}\nolimits}
\newcommand{\R}{\mathop{\mathcal R}\nolimits}
\newcommand{\T}{\mathop{\mathcal T}\nolimits}
\newcommand{\F}{\mathop{\mathcal F}\nolimits}
\newcommand{\N}{\mathop{\mathcal N}\nolimits}
\newcommand{\PP}{\mathop{\mathcal P}\nolimits}
\newcommand{\q}{\mathop{\mathfrak q}\nolimits}
\newcommand{\deltaK}{\delta^{\rm Ku}}


\newcommand{\rank}{\mathop{\rm rank}\nolimits}
\newcommand{\image}{\mathop{\rm Im}\nolimits}
\newcommand{\sgn}{\mathop{\rm sgn}\nolimits}
\newcommand{\Hom}{\mathop{\mbox{\rm Hom}}\nolimits}
\newcommand{\Ker}{\mathop{\mbox{\rm Ker}}\nolimits}
\newcommand{\Br}{\mathop{\mbox{\rm Br}}\nolimits}
\newcommand{\mapdown}[1]{\Big\downarrow
 \rlap{$\vcenter{\hbox{$\scriptstyle#1$}}$ }}

\newcommand{\maru}{\mathrel{
\setlength{\unitlength}{.1cm}
\begin{picture}(1.5,2.5)(0,0)
\put(0.75,1){\circle{0.75}}
\end{picture}
}}

\title{Kolyvagin systems of rank 0
and 
Selmer groups for self-dual Galois representations}
\author{Masato Kurihara and Ryotaro Sakamoto}
\date{}
\maketitle

\begin{abstract}
We develop a theory of Kolyvagin systems of rank $0$ for self-dual $p$-adic Galois representations over number fields, and 
prove a general structure theorem showing that the Bloch-Kato Selmer group is completely determined 
by only finitely many elements of the associated system, a phenomenon specific to self-dual representations. 
For a rational elliptic curve, combining this result with analytic elements $\deltaK_n$ arising from modular symbols 
yields an effective structure theorem for the Selmer groups, a formula for the $p$-Selmer rank, and a criterion for the bijectivity of the natural mod $\ell$ reduction maps on the $p$-Selmer group (extending those on the Mordell-Weil group) for finite sets of Kolvagin primes $\ell$.
\end{abstract}

\setcounter{section}{-1}
\section{Introduction} \label{Intro}

In this paper, we systematically study the theory of Kolyvagin systems of rank $0$ (also known as Kolyvagin systems of Gauss sum type) and 
the analytic quantities $\delta_{n}$ associated to the Kolyvagin systems, as a sequel to our previous papers 
\cite{Ku2012}, \cite{Ku2021}, \cite{Sa2021}, \cite{Sa2022}, \cite{Sa2024}.

In this paper, we consider general $p$-adic Galois representations that are {\it self-dual}.
Let $k$ be a number field, and $S$ a finite set of places including infinite and $p$-adic places where $p$ is an odd prime.
We denote by $G_{k,S}$ the Galois group of the maximal extension of $k$ unramified outside $S$. 
Suppose that  $F/\QQ_{p}$ is a finite extension, and $R$ is the ring of integers of $F$ with prime element $\pi$. 
We consider a free $R$-module $T$ of finite rank with continuous $G_{k,S}$-action. 
We assume that $T$ is {\it self-dual}, and also that it is a de Rham representation for any $p$-adic prime of $k$.
Put $V=T \otimes F$ and $A=V/T=T \otimes F/R$.  
We study the structures of the Selmer groups $H^1_{f}(k, A)$, $H^1_{f}(k,T/\pi^n)$ with $n \in \ZZ_{>0}$ 
where the local conditions of these Selmer groups are due to Bloch and Kato \cite{BlochKato}; 
more precisely, see \S \ref{Section1}.
Let $\{\delta_{m}\}_{m}$ be the system associated with a Kolyvagin system of rank $0$ satisfying certain conditions 
(see §2.1 for the definitions of Kolyvagin system of rank $0$ and its associated system). 
One of our main theorems is that, for a suitably chosen $n$ such that $\delta_{n}$ satisfies a certain condition, 
the structure of $H_{f}^{1}(k,A)$ is completely determined by merely a finite number of elements $\delta_{d}$ with $d \mid n$ (more precisely, see Theorem 4.1).
We emphasize that this remarkable property is specific to self-dual Galois representations $T$, and does not hold in general,
as we explained in \cite{Ku2021} \S \S 1 and 3 for the Selmer group $H^1_{f}(k, T/p)$ with the representations $T$ attached to a rational elliptic curve and the multiplicative group.  

The most typical and standard example to which we can apply the above theorem is the classical Selmer group of an elliptic curve.  
In the rest of this Introduction, we discuss in detail the case of rational elliptic curves.
Let $E$ be an elliptic curve over $\QQ$ of conductor $N_E$, $R=\ZZ_{p}$, and take $T=T_{p}(E)$ to be the Tate module.
Then $A=T \otimes \QQ_{p}/\ZZ_{p}=E[p^{\infty}]$ and $H^1_{f}(k, A)$ is the classical Selmer group $\Sel(\QQ, E[p^{\infty}])$, which sits in a short exact sequence 
$0 \to E(\QQ) \otimes \QQ_{p}/\ZZ_{p} \to \Sel(\QQ, E[p^{\infty}]) \to \sha(E/\QQ)[p^{\infty}] \to 0$.
We assume that $p$ is a good reduction prime $>2$ and that the Galois action on $E[p^{\infty}]$ is surjective 
to apply the theory of Kolyvagin systems without difficulty.  
For simplicity, we also assume in Introduction that $E(\QQ_{p})$ has no point of order $p$, $E(\QQ_{p})[p]=0$. 
This condition is much weaker than $p$ being non-anomalous, i.e., $E(\FF_{p})[p]=0$.
For the moment, we fix a positive integer $N$ and define $\N$ to be the set of 
squarefree positive integers whose prime divisors $\ell$ 
satisfy the conditions $\ell \nmid  N_E$, $\ell \equiv 1$ (mod $p^N$), and 
$E(\FF_{\ell})/p^N \simeq \ZZ/p^N$ ($\ell$ is called a Kolyvagin prime).
In this situation, using modular symbols, we concretely define a family $\{\delta_{n}^{\rm Ku}\}_{n \in \N}$ of elements in $\ZZ/p^N$ (see (\ref{ModularSymbolDelta}) in \S \ref{RationalEllipticCurve1}). 
We note here that these elements $\delta^{\rm Ku}_{n}$ can easily be computed numerically.
Our first theorem in this setting is that there is a Kolyvagin system of rank $0$ whose associated system is 
$\{\delta_{n}^{\rm Ku}\}_{n}$ (see Theorem \ref{T2}). 
This theorem improves on our previous results in \cite{Ku2012}, \cite{Ku2021}, \cite{Sa2022}. 
In fact, unlike in \cite{Ku2012} and \cite{Ku2021}, we can define the system on the entire set $\N$, and 
unlike in \cite{Ku2012}, \cite{Ku2021}, \cite{Sa2022}, we do not need the conditions on the Tamagawa factor 
and the reduction type for $p$.

We can use this Kolyvagin system and the associated system $\{\delta_{n}^{\rm Ku}\}_{n}$ 
to determine the structure of $\Sel(\QQ, E[p^{\infty}])$.
We assume that the Iwasawa main conjecture for the cyclotomic $\ZZ_{p}$-extension $\QQ_{\infty}/\QQ$ holds.
Thanks to significant contributions by numerous researchers, this conjecture is known to hold in most cases 
(concerning the precise statement and the development, see \S \ref{RationalEllipticCurve1}). 
We call this conjecture the cyclotomic main conjecture in this paper. 

Let $\Tam_E$ be the Tamagawa factor. 
We take $N$ sufficiently large (cf. \S \ref{StructuretheoremSelmergroups}).
Under the cyclotomic main conjecture, 
Castella and Sano recently proved in \cite{CastellaSano} the existence of $n \in \N$ such that $\ord_p \delta^{\rm Ku}_n=\ord_p \Tam_E$. 
This was Chan-Ho Kim's refinement of a conjecture of the first author (cf. \cite{ChanHoKim} Conjecture 1.9 and 
\cite{Ku2021} Conjecture 1.1). 
Suppose that $\ord_p \delta^{\rm Ku}_n=\ord_p \Tam_E$.
Then we prove in our structure theorem (see Theorem \ref{StructureTheorem}) that the collection $\{\delta^{\rm Ku}_d\}_{d \vert n}$, where $d$ ranges over the divisors of $n$, determines the structure of $\Sel(\QQ, E[p^{\infty}])$.  
Since each $\delta^{\rm Ku}_{d}$ is easy to compute and there are only finitely many $d \vert n$, this yields an efficient algorithm once we find such an $n$ (which is computationally easy to find in practice).
As we mentioned above, the phenomenon that finitely many $\delta^{\rm Ku}_d$ determine the structure is specific to {\it self-dual representations}.

When we consider $H^1_{f}(\QQ, E[p]) = \Sel(\QQ, E[p])$, we obtain simple and beautiful theorems. 
Concerning the dimension of $\Sel(\QQ, E[p])$, we get Theorem \ref{T4}.
This theorem proves a refined version of Conjecture 1.7 in \cite{Ku2021}.
In fact, $p \nmid \Tam_E$ is not assumed in this refinement. 

Beyond its application to determining the structure of Selmer groups, $\delta^{\rm Ku}_n$ has the following remarkable property.  
Consider the natural reduction map 
$$r_{n}: \Sel(\QQ,E[p]) \to \bigoplus_{\ell \mid n} E(\QQ_{\ell})/p \stackrel{\simeq}{\longrightarrow} 
\bigoplus_{\ell \mid n} E(\FF_{\ell})/p \simeq \FF_{p}^{\oplus \nu(n)}$$
for $n \in \N$ where $\nu(n)$ is the number of primes dividing $n$. 
This map $r_{n}$ is an extension to the Selmer group of the natural map $E(\QQ)/p \to \bigoplus_{\ell \mid n} E(\FF_{\ell})/p$, which is obtained by assembling the mod $\ell$ reduction maps.
We prove that $\delta^{\rm Ku}_n$ controls the map $r_n$ in the following way. 
Suppose that $\nu(n)= \dim_{\FF_{p}} \Sel(\QQ,E[p])$.
Then we prove in Theorem \ref{T5} that $r_n$ is bijective if and only if 
$\ord_{p} \delta^{\rm Ku}_n = \ord_{p} \Tam_E$. 
This is a refined version of Conjecture 1.3 in \cite{Ku2021}, which we prove in Theorem \ref{T5}.
For a more precise statement, see Theorem \ref{T5}. 
This phenomenon is explained in detail in \cite{Ku2021} under the assumption that $p$ is prime to $\Tam_E$.


We will treat elliptic curves over a general number field and more general $p$-adic representations in our forthcoming paper. 

The first author would like to thank F. Castella and Chan-Ho Kim for many fruitful discussions on the topic of this paper. 
He is also grateful to T. Sano and T. Kataoka for helpful discussions on topics related to this paper.  
The first author was supported by JSPS KAKENHI Grant Number 26K06731.
The second author was supported by JSPS KAKENHI Grant Number JP24K16886.

\vspace{5mm}

\noindent{\bf Declaration of AI use.} During the preparation of this paper, the authors used ChatGPT and Gemini to assist with 
language editing and to improve the clarity of the mathematical exposition.

\section{General Setting on Kolyvagin systems} \label{Section1}

\subsection{Self-dual representations} \label{SubsectionSelf-DualRep}

Let $k$ be a number field.
For a finite set $S$ of places of $k$, which contains all infinite places and $p$-adic places,  
we denote by $G_{k,S}$ the Galois group of $k_{S}/k$ where 
$k_S$ is the maximal extension in an algebraic closure of $k$ unramified outside $S$. 

Instead of stating a general theory, we restrict ourselves to the following simple setting. 
Let $R$ be a complete discrete valuation ring of mixed characteristics with finite residue field of characteristic $p>2$.
We suppose that $\pi$ is a prime element of $R$, and $F$ is the fraction field of $R$. 
In this paper, we study self-dual $p$-adic representations. 
We consider a free $R$-module $T$ of rank $2d$ with continuous $G_{k,S}$-action such that there is a non-degenerate skew-symmetric pairing 
$$T \times T \to R(1),$$
which implies an isomorphism $T \stackrel{\simeq}{\longrightarrow} \Hom_{R}(T,R(1))$ of $R[G_{k,S}]$-modules
where $(1)$ is the Tate twist. \\

We fix  $N \in \ZZ_{>0}$, and consider $\R=R/\pi^{N}$ and $\T=T/\pi^{N}$.
We take $t \in \ZZ_{>0}$ such that $p^{t}\R=0$.

\subsection{Local conditions} \label{LocalConditions}

For any finite prime $v$ of $k$, we denote by $k_{v,nr}$ the maximal unramified extension of $k_{v}$.
For any $G_{k_{v}}$-module $M$, we define 
$$H^1_{nr}(k_{v}, M)= \Ker(H^1(k_{v},M) \to H^1(k_{v,nr},M)).$$ 

Let $T$, $V$, $\T$ be as above. 

We define $H^1_{f}(k_{v},V)$ as in Bloch-Kato \cite{BlochKato}. 
Namely, for a prime $v$ which is prime to $p$, we set 
$$H^1_{f}(k_{v},V)=H^1_{nr}(k_{v},V),$$
and for a $p$-adic prime $v$, we set
$$H^1_{f}(k_{v},V)= \Ker(H^1(k_{v},V) \to H^1(k_{v},V \otimes B_{\rm cris})).$$
Since $V$ is self-dual, the cup product pairing gives a perfect pairing
$$H^1(k_{v},V) \times H^1(k_{v},V) \to H^2(k_{v},F(1)) \simeq F,$$
and the orthogonal complement of $H^1_{f}(k_{v},V)$ coincides with $H^1_{f}(k_{v},V)$ itself 
by \cite{BlochKato} Proposition 3.8.
This shows that 
$$\dim_F H^1_{f}(k_{v},V)=\frac{1}{2}\dim_F H^1(k_{v},V).$$


For any finite prime $v$, we define $H^1_{f}(k_{v},T)$ by
$$H^1_{f}(k_{v},T)= \Ker(H^1(k_{v},T) \to H^1(k_{v},V)/H^1_{f}(k_{v},V))$$

For any positive integer $N$, we define $H^1_{f}(k_{v},T/\pi^N)$ to be the image of 
$H^1_{f}(k_{v},T)$ under the natural map $H^1(k_{v},T) \to H^1(k_{v},T/\pi^N)$.
Recall that we introduced the notation $\R=R/\pi^{N}$ and $\T=T/\pi^{N}$, fixing $N$.
The following property can be easily checked. 

\begin{Lemma} \label{LocalDuality}
For any $v$, $H^1_{f}(k_{v},\T)$ is the orthogonal complement of $H^1_{f}(k_{v},\T)$ itself
with respect to the cup product pairing of $H^1(k_{v},\T)$.
\end{Lemma}

\begin{proof}
Since $H^1(k_{v},T)/H^1_{f}(k_{v},T)$ is free as an $R$-module, 
we know that $H^1_{f}(k_{v},T)/\pi^N \to H^1(k_{v},T)/\pi^N$ is injective.
By definition, the image coincides with $H^1_{f}(k_{v},\T)$ in  $H^1(k_{v},\T)$.
This shows that the natural map
$$H^1_{f}(k_{v},T)/\pi^N \simeq H^1_{f}(k_{v},\T)$$
is bijective. 
Therefore, putting $s=\dim_F H^1_f(k_{v},V)$, we know that 
the length of $H^1_{f}(k_{v},\T)$ as an $R$-module is 
$sN+ \length H^0(k_{v}, A)/\pi^N$ where  $A=V/T$, since 
$H^1(k_{v},T)$ has $R$-rank $s$.

On the other hand, since 
\begin{equation} \label{Eq001}
0 \to (H^1(k_{v},T)/H^1_{f}(k_{v},T))\otimes R/\pi^N \to H^1(k_{v},\T)/H^1_{f}(k_{v},\T)
\to H^2(k_{v}, T)[\pi^N] \to 0
\end{equation}
is exact and the $R$-rank of $H^1(k_{v},T)/H^1_{f}(k_{v},T)$ is also $s$,
we know that 
$$\length  H^1(k_{v},\T)/H^1_{f}(k_{v},\T)=sN+\length H^2(k_{v}, T)[\pi^N].$$
Thus, by the local duality we get 
$$\length  H^1(k_{v},\T)/H^1_{f}(k_{v},\T)=\length H^1_{f}(k_{v},\T).$$
By definition, $H^1_{f}(k_{v},\T)$ is orthogonal to itself. 
Therefore, from the above equality on the lengths, 
we know that $H^1_{f}(k_{v},\T)$ is the exact annihilator of itself. 
\end{proof}

To simplify the notation, we write $H^1(L,M)/H^1_{f}(L,M)$ as $H^1_{/f}(L,M)$ 
for any local field $L$ and any Galois module $M$.

\begin{Lemma}
The local condition $H^1_{f}(k_{v},\T)$ is cartesian in the sense of \cite{Sa2021} Definition 2.11 (cf. \cite{MR} Definition 1.1.4).
Namely, the natural map $\T/\pi=T/\pi \to \T=T/\pi^N$ defined by multiplication by $\pi^{N-1}$ induces 
an injective homomorphism $H^1_{/f}(k_{v},\T/\pi) \to H^1_{/f}(k_{v},\T)$. 
\end{Lemma}

\minCDarrowwidth=1.0pc

\begin{proof}
Considering the exact sequence (\ref{Eq001}), we have a commutative diagram of exact sequences:
$$
\begin{CD}
0 @>>> H^1_{/f}(k_{v},T)\otimes R/\pi^n  @> >> 
H^1_{/f}(k_{v},T/\pi^n) @> >> H^2(k_{v}, T)[\pi^n]  @>>> 0 \\
@. @VV a V @VV b V @VV c V @. \\
0 @>>> H^1_{/f}(k_{v},T)\otimes R/\pi^{n+1} @>> > 
H^1_{/f}(k_{v},T/\pi^{n+1})@
>> > H^2(k_{v}, T)[\pi^{n+1}]  @>>> 0 .
\end{CD}
$$
Since $a$ is induced by multiplication by $\pi$ and $c$ is the natural inclusion, both $a$ and $c$ are injective. 
Therefore, $b$ is also injective, and we obtain the conclusion. 
\end{proof}

\begin{Remark}
\begin{rm}
If we consider a more general Gorenstein ring $\R'$, for example, $\R'=\R/\pi^N[\Gal(K/k)]$ where 
$K/k$ is a finite abelian extension, then $H^1_{f}(k_v, T \otimes \R')$ is not cartesian, in general. 
\end{rm}
\end{Remark}

We can also show that $H^1_{f}(k_{v},\T)$ coincides with the kernel of 
$H^1(k_{v},\T) \to H^1(k_{v},A)/H^1_{f}(k_{v},A)$ where 
$H^1_{f}(k_{v},A)$ is defined to be the image of $H^1_{f}(k_{v},V)$.

If $v$ is not in $S$, it is easy to see that $H^1_{f}(k_{v},T)$ and $H^1_{f}(k_{v},\T)$ coincide with $H^1_{nr}(k_{v}, T)$ and $H^1_{nr}(k_{v},\T)$, respectively. 

%

For a $p$-adic prime $v$, we define $H^1_{\rm can}(k_{v},\T)$ to be the image of $H^1(k_{v},T)$ under the canonical homomorphism. 
This subgroup is expressed as $H^1_{\F_{\rm can}}(k_{v},\T)$, and the condition is 
called the ``canonical" Selmer structure in Mazur and Rubin \cite{MR}. 
We use the simple notation $H^1_{\rm can}(k_{v},\T)$ rather than $H^1_{\F_{\rm can}}(k_{v},\T)$.
This local condition is also cartesian in the sense of \cite{Sa2021} Definition 2.11 since 
there is a natural injection $H^1(k_{v},\T)/H^1_{\rm can}(k_{v},\T) \hookrightarrow H^2(k_{v}, T)$.

\vspace{5mm}

\subsection{Kolyvagin primes} \label{sebsectionKolyvaginprimes}

From now on, we assume the conditions (i), (ii), (iii) in Hypothesis 2.7 in \cite{Sa2021}, which we call 
(H1), (H2), (H3) in this paper.
We denote by ${\mathcal H}$ the Hilbert class field of $k$. 
We put $k_{p^{n}}={\mathcal H}k(({\mathcal O}_{k}^{\times})^{1/p^n})$
where $({\mathcal O}_{k}^{\times})^{1/p^n}=
\{u \in \overline{k} \mid u^{p^{n}} \in {\mathcal O}_{k}^{\times}\}$.
We define $k_{p^{\infty}}=\bigcup_{n>0} k_{p^{n}}$, and 
$k(T)_{p^{\infty}}=k_{p^{\infty}}k(T)$ where $k(T)$ is the field corresponding to the kernel of $G_{k,S} \to \Aut(T)$
induced by the action of $G_{k,S}$ on $T$. \\
(H1) $T/\pi T$ is an irreducible $R/\pi[G_{k,S}]$-module.\\
(H2) There is $\tau \in G_{k_{p^{\infty}}}$ such that $T/(1-\tau)T$ is free of rank $1$ over $R$. \\
(H3) $H^1(\Gal(k(T)_{p^{\infty}}/k), T/\pi T)=0$

We assume (H1)-(H3) throughout the general theory. 
These conditions are satisfied for the Tate module of an elliptic curve over $\QQ$ with surjective $p$-adic representation, 
which we will study in \S \ref{EllipticCurves}.  

The condition (iv) of Hypothesis 2.7 in \cite{Sa2021} is the condition $p>3$ in our setting. 
This condition is used to guarantee the existence of useful primes in the Chebotarev density arguments.
However, the second author proved in \cite{Sa2024} the existence of useful primes in our setting, even when $p=3$, so we do not need to assume the condition (iv) in \cite{Sa2021} when we develop the theory of Kolyvagin systems.  

\vspace{5mm}


For a prime $\ell \notin S$, $\T$ is unramified at $\ell$, so the Frobenius $\Frob_{\ell}$ acts on $\T$. 
We define $P(\T)$ to be the set of primes $\ell$ of $k$ such that $\ell \notin S$, $N(\ell) \equiv 1$ (mod $p^t$), 
$N(\ell)$ splits completely in $k/\QQ$, and that 
$\T/(\Frob_{\ell}-1)\T$ is free of rank $1$ over $\R=R/\pi^N$ where $N(\ell)$ is the norm of $\ell$.  
By our assumptions, $P(\T)$ is an infinite set. 
A prime $\ell \in P(\T)$ is called a {\it Kolyvagin prime for} $\T$.
(For the definition of Kolyvagin primes, more conditions are needed when we use Euler system arguments, but we do not 
study Euler systems in this paper, so we adopt the above definition.)

We note that $k_{\ell} \simeq \QQ_{N(\ell)}$ for $\ell \in P(\T)$ by our assumption that $N(\ell)$ splits completely. 
For $\ell \in P(\T)$, the $\Frob_{\ell}$-invariant part $\T^{\Frob_{\ell}-1}$ 
is also free of rank $1$ over $\R$ (\cite{MR} Lemma 1.2.3).
Following Mazur and Rubin, we define $H^1_{\rm tr}(k_{\ell},\T)$ 
to be the kernel of $H^1(k_{\ell},\T) \to H^1(k_{\ell}(\mu_{N(\ell)}),\T)$.
We have a decomposition (\cite{MR} Lemma 1.2.4)
$$H^1(k_{\ell},\T)=H^1_{f}(k_{\ell},\T) \oplus H^1_{\rm tr}(k_{\ell},\T).$$
Both $H^1_{f}(k_{\ell},\T)$ and $H^1_{\rm tr}(k_{\ell},\T)$ are free of rank $1$, and $H^1(k_{\ell},\T)$ is free of rank $2$. 
We know that $H^1_{\rm tr}(k_{\ell},\T)$ is cartesian, and is the exact annihilator of itself under the cup product pairing (\cite{MR} Proposition 1.3.2).

\vspace{5mm}

When $v$ is an infinite place, we have $H^1(k_v, \T)=0$ since $p>2$. 
Therefore, we define $H^1_f(k_v, \T)=0$ in this case.

\subsection{Selmer structures}

For $\R=R/\pi^N$ and $\T=T/\pi^N$, giving 
a Selmer structure $\F$ on $\T$ means giving a finite set $S(\F)$ of places of $k$ containing $S$, and 
to give a collection of $\R$-submodules $H^1_{\F}(k_{v},\T)$ 
for all $v \in S(\F)$. 
Note that $H^1_{\F}(k_{v},\T)=0$ for any infinite place $v$ since $H^1(k_{v},\T)=0$ as $p>2$.

We put $H^1_{/\F}(k_{v},\T)=H^1(k_{v},\T)/H^1_{\F}(k_{v},\T)$ and define the $\F$-Selmer module by
$$H^1_{\F}(k,\T)=\Ker( H^1(G_{k,S(\F)}, \T) \to \bigoplus_{v \in S(\F)} H^1_{/\F}(k_{v},\T)).$$
We also use the notation $H^1_{/*} (k_{v},\T)=H^1(k_{v},\T)/H^1_{*}(k_{v},\T)$ where 
$*=f$, ${\rm can}$, ${\rm tr}$, etc. 

Let $S_{\rm ram}(T)$ be the set of places that are ramified in $T$, and $S_{p}$, $S_{\infty}$ the set of all 
$p$-adic places and of all infinite places, respectively.
We define the {\it finite Selmer structure} ${\F[f]}$ by 
$S(\F[f])=S_{\rm ram}(T) \cup S_{p} \cup S_{\infty}$, and  
$H^1_{\F[f]}(k_{v},\T)= H^1_{f}(k_{v},\T)$ for all $v \in S(\F[f])$ (it is defined to be zero if $v$ is an infinite place 
as we explained above). 
We simply write $f$ for $\F[f]$ if no confusion arises.  
Therefore, 
\begin{eqnarray*}
H^1_{f}(k,\T)=H^1_{\F[f]}(k,\T)&=&\Ker( H^1(G_{k,S}, \T) \to \bigoplus_{v \in S} H^1_{/f}(k_{v},\T))\\
&=&\Ker( H^1(k, \T) \to \bigoplus_{v} H^1_{/f}(k_{v},\T))
\end{eqnarray*}
where $v$ runs over all places of $k$. 
When $T$ is the Tate module of an elliptic curve $E$ over $k$ and $R=\ZZ_p$, then 
$H^1_{f}(k,T/p^N)$ coincides with the classical Selmer group $\Sel(k,E[p^N])$ since 
$H^1_{f}(k_{v},T/p^N)=E(k_{v})/p^N$.

We denote by $\F[f_{\mathrm{can}}]$ or simply by $f_{\mathrm{can}}$ the canonical Selmer structure $\F_{\rm can}$ of Mazur and Rubin \cite{MR} Definition 3.2.1, which is defined by 
$H^1_{\F[f_{\mathrm{can}}]}(k_{v},\T)= H^1_{\rm can}(k_{v},\T)$ for a $p$-adic prime $v$, and 
$H^1_{\F[f_{\mathrm{can}}]}(k_{v},\T)= H^1_{f}(k_{v},\T)$ otherwise.
We adopt this notation rather than the notation $\F_{\rm can}$ in order to clarify the difference between this Selmer structure and the finite Selmer structure $\F[f]$.  
Thus we have 
\begin{eqnarray*}
H^1_{f_{\mathrm{can}}}(k,\T)&=&
H^1_{\F[f_{\mathrm{can}}]}(k,\T)\\
&=&
\Ker( H^1(k, \T) \to \bigoplus_{v \nmid  p} H^1_{/f}(k_{v},\T)
\oplus
\bigoplus_{v \mid  p} H^1_{/{\rm can}}(k_{v},\T)).
\end{eqnarray*}


Let $P(\T)$ be the set of Kolyvagin primes as in the previous subsection. 
We denote by $\N(\T)$ the set of squarefree ideals whose prime divisors are in $P(\T)$. 
We include the unit ideal $(1)$ in $\N(\T)$. 
For $n \in \N(\T)$, we denote by $\nu(n)$ the number of prime ideals dividing $n$. 
Let $a$, $b$, $c$ be ideals such that $abc \in \N(\T)$. 
For a Selmer structure $\F$, we define a Selmer structure $\F^a_b(c)$ in the following way:
$S(\F^a_b(c))=S(\F) \cup \{v \vert v \ \mbox{divides} \ abc\}$,  
$H^1_{\F^a_b(c)}(k_{v},\T)=H^1(k_v,\T)$ if $v$ divides $a$,
$H^1_{\F^a_b(c)}(k_{v},\T)=0$ if $v$ divides $b$,
$H^1_{\F^a_b(c)}(k_{v},\T)=H^1_{\rm tr}(k_v,\T)$ if $v$ divides $c$, and 
$H^1_{\F^a_b(c)}(k_{v},\T)=H^1_{\F}(k_v,\T)$ otherwise. 
When $a=(1)$ (resp. $b=(1)$, $c=(1)$), we write $\F_b(c)$ (resp. $\F^a(c)$, $\F^a_b$) for $\F^a_b(c)$, etc.

For the Selmer structure $\F[f]$, we use the notation $H^1_{f^a_b(c)}(k,\T)$, $H^1_{f^a_b(c)}(k_{v},\T)$, which means 
$H^1_{\F[f]^a_b(c)}(k,\T)$, $H^1_{\F[f]^a_b(c)}(k_{v},\T)$, respectively. 
The following property will be used in the subsequent sections. 
For any $n \in \N(\T)$, we consider the Selmer structure $\F[f](n)$. 
Then,  
\begin{equation} \label{selfduality}
\mbox{$H^1_{f(n)}(k_{v},\T)$ is the orthogonal complement of $H^1_{f(n)}(k_{v},\T)$ itself for all places $v$.}
\end{equation}
This is a consequence of Lemma \ref{LocalDuality} and what we explained in \S \ref{sebsectionKolyvaginprimes}. 

\vspace{5mm}



\section{Kolyvagin systems}

For a zero-dimensional Gorenstein local ring $\R$ and an $\R$-module $M$, we define the linear dual $M^{*}$ 
by $M^{*}=\Hom_{\R}(M, \R)$. 
For any integer $r \geq 0$,  
the $r$-th exterior bidual module is defined by 
$$\bigcap_{R}^r M =(\bigwedge_{R}^r M^{*})^{*}.$$
The following lemma was proved by the second author in \cite{Sa2021} (see just before Definition B.2 in \cite{Sa2021}), 
and will be used many times later.

\begin{Lemma} \label{L21}
For a zero-dimensional Gorenstein local ring $\R$ and an integer $r \geq0$, suppose that $f: M \to F$ is  
a homomorphism of $\R$-modules where $F$ is free of rank $s \leq r$. 
We denote by $K$ the kernel of $f$.  
Then $f$ induces a natural homomorphism 
$$\bigcap_{\R}^r M \to \bigcap_{\R}^{r-s} K \otimes \det F.$$
\end{Lemma}

From now on, we assume that $R$ and $\R=R/(\pi^N)$ are as in the previous section. 
For $\ell \in P(\T)$, we denote by $\kappa(\ell)$ the residue field of $\ell$, and fix a generator of $\kappa(\ell)^{\times}$. 
Let $\F$ be a Selmer structure.
For a Kolyvagin prime $\ell$ that is not in $S(\F)$, let
$$\partial_{\ell}: H^1(k, \T) \to H^1(k_{\ell}, \T) \to H^1_{/f}(k_{\ell}, \T)$$
be the natural map. 
For $r>0$ and $n \in \N(\T)$ such that $\ell \mid n$, by Lemma \ref{L21} and the exact sequence 
$$0 \to H^1_{\F_{\ell}(n/\ell)}(k, \T) \to  H^1_{\F(n)}(k, \T) \to H^1_{/f}(k_{\ell}, \T),$$
$\partial_{\ell}$ induces 
$$\partial_{\ell}^{*}: \bigcap_{\R}^r H^1_{\F(n)}(k, \T) \to 
H^1_{/f}(k_{\ell}, \T) \otimes  \bigcap_{\R}^{r-1} H^1_{\F_{\ell}(n/\ell)}(k, \T).$$

Consider the finite-singular map $\varphi_{\ell}: H^1_{f}(k_{\ell}, \T) 
\stackrel{\simeq}{\longrightarrow} H^1_{/f}(k_{\ell}, \T)$ 
of Mazur and Rubin (\cite{MR} Lemma 1.2.3), using the fixed generator of 
$\kappa(\ell)^{\times}$ for each $\ell$.
We define $\phi_{\ell}$ by
$$\phi_{\ell}:  H^1(k, \T) \to H^1(k_{\ell}, \T) \to H^1_{/{\rm tr}}(k_{\ell}, \T) \simeq
H^1_{f}(k_{\ell}, \T) \stackrel{\varphi_{\ell}}{\longrightarrow} H^1_{/f}(k_{\ell}, \T).$$
Then, by Lemma \ref{L21} and the exact sequence
$$0 \to H^1_{\F_{\ell}(n/\ell)}(k, \T) \to  H^1_{\F(n/\ell)}(k, \T) \stackrel{\phi_{\ell}}{\longrightarrow} 
H^1_{/f}(k_{\ell}, \T),$$
$\phi_{\ell}$ induces 
$$\phi_{\ell}^{*}: \bigcap_{\R}^r H^1_{\F(n/\ell)}(k, \T) \to 
H^1_{/f}(k_{\ell}, \T) \otimes  \bigcap_{\R}^{r-1} H^1_{\F_{\ell}(n/\ell)}(k, \T).$$

\subsection{Definition of Kolyvagin systems} \label{DefinitionKolyvaginSystems}

Suppose that $r$ is a positive integer. 
Then a Kolyvagin system of rank $r$ is a system 
$$\{\kappa_{n}\}_{n \in \N(\T)} \in \prod_{n \in \N(\T)} \bigcap_{\R}^r H^1_{\F(n)}(k, \T) $$
satisfying the relations
$$\partial_{q}^{*}(\kappa_{n})=\phi_{q}^{*}(\kappa_{n/q})$$
in 
$H^1_{/f}(k_{q}, \T) \otimes  \bigcap_{\R}^{r-1} H^1_{\F_{q}(n/q)}(k, \T)$
for any $n \in \N(\T)$ and any prime $q$ dividing $n$. 

\vspace{5mm}


We denote by $\KS_{r}(\F, \T)$ the set of all Kolyvagin systems of rank $r$. 
It is naturally an $\R$-module. 
Let $\chi(\F)$ be the core rank of the Selmer structure $\F$ (\cite{MR} Definition 4.1.11).
If $r=\chi(\F)$, we simply write 
$\KS(\F, \T)$ for $\KS_{r}(\F, \T)$.

\vspace{5mm}

Next, we define another kind of Kolyvagin system. 
Let $\F$ be a Selmer structure. 
For any $\ell \in P(\T)$, we define 
$C_{\ell}=H^1_{/f}(k_{\ell}, \T)$. 
A Kolyvagin system of Gauss sum type for $(\F,\T)$ in the terminology of the first author, which is 
the Kolyvagin system of rank $0$ in the terminology of the second author, 
is a system
of elements 
$$\kappa_{n,\ell} \in H^1_{\F(n)^{\ell}}(k, \T) \otimes C_{\ell}^{*}$$ 
where $n$ runs over $\N(\T)$ and $\ell$ runs over 
Kolyvagin primes which are prime to $n$, 
satisfying the following relations:
\def\labelenumi{(\theenumi)}
\begin{enumerate}
\item $\partial_{q}(\kappa_{n, \ell})=\phi_{q}(\kappa_{n/q, \ell})$ in $C_q \otimes C_{\ell}^{*}$ 
for any prime $q$ dividing $n$.
\item $\partial_{\ell}(\kappa_{n, \ell})$ does not depend on $\ell$.
Here, we regard $\partial_{\ell}$ as a homomorphism
$$ H^1_{\F(n)^{\ell}}(k, \T) \otimes C_{\ell}^{*}
\stackrel{\partial_{\ell} \otimes 1}{\longrightarrow}
C_{\ell} \otimes C_{\ell}^{*} \simeq R/\pi^N.
$$
Namely, $\partial_{\ell}(\kappa_{n, \ell})$ is an element in $R/\pi^N$.
We write $\delta_n \in R/\pi^N$ for this value. 
\item $\phi_{\ell}(\kappa_{n, \ell})=-\delta_{n\ell}$ 
where we also regard $\phi_{\ell}$ as a homomorphism
$$ H^1_{\F(n)^{\ell}}(k, \T) \otimes C_{\ell}^{*}
\stackrel{\phi_{\ell} \otimes 1}{\longrightarrow}
C_{\ell} \otimes C_{\ell}^{*} \simeq R/\pi^N.
$$

\end{enumerate}
Namely, it is a system
$$\{\kappa_{n, \ell}\} \in \prod_{n\ell \in \N(\T)} 
H^1_{\F(n)^{\ell}}(k, \T) \otimes C_{\ell}^{*}$$
satisfying the above properties. 
By the definition of $H^1_{\F(n)^{\ell}}(k, \T)$, we also have 
$$\phi_{q}(\kappa_{n, \ell})=0$$
for any prime $q$ dividing $n$. 

By definition, each Kolyvagin system of rank $0$ (of Gauss sum type) yields a system 
$$\{\delta_{n}\}_{n}
\in \prod_{n \in \N(\T)} R/\pi^N.$$
We call $\{\delta_{n}\}_{n}$ the associated system with $\{\kappa_{n, \ell}\}_{n, \ell}$, and
sometimes denote it by $\{\delta(\kappa_{n, \ell})\}_{n}$.

\begin{Remark}
\begin{rm}
(1) We have slightly modified the definition of the Kolyvagin system of rank $0$ (of Gauss sum type) in 
our original papers \cite{Ku5}, \cite{Ku6}, \cite{Ku2012}, \cite{Sa2021}, \cite{Sa2022}, namely 
$\kappa_{n, \ell}$ in our conventions is in the cohomology $\otimes C_{\ell}^{*}$.
Once we fix an isomorphism $\epsilon_{\ell}: C_{\ell} \stackrel{\simeq}{\longrightarrow} \R$ 
(namely once we take and fix a generator $\epsilon_{\ell} \in C_{\ell}^{*}$) for each $\ell \in P(\T)$
as we did in our previous papers, 
we get a system 
$$\{\kappa_{n, \ell}'\} \in \prod_{n\ell \in \N(\T)} 
H^1_{\F(n)^{\ell}}(k, \T)$$
from our Kolyvagin system $\{\kappa_{n, \ell}\}$ of rank $0$ (of Gauss sum type).
This is the system we studied in our previous papers. \\
(2) Even when we use the terminology ``Kolyvagin systems of rank $0$", 
one should note that they are families of elements of cohomology groups, namely 
elements in $\bigcap^1$ of cohomology groups, 
while usual Kolyvagin systems of rank $r$ are families of elements of $\bigcap^{r}$ of cohomology groups.  
\end{rm}
\end{Remark}

We denote by $\KSG_{0}(\F, \T)$ the set of all Kolyvagin systems of rank $0$ (of Gauss sum type). 
This is an $\R$-module. 
If $\chi(\F)=0$, we simply write 
$\KSG(\F, \T)$ for $\KSG_{0}(\F, \T)$.


\vspace{5mm}

\subsection{Construction of Kolyvagin systems of rank $0$}

In this subsection we consider the finite Selmer structure $\F[f]=f$ and the canonical Selmer structure $\F[f_{\mathrm{can}}]=f_{\mathrm{can}}$. 
We first begin with the following lemma. 

\begin{Lemma} For a $p$-adic prime $v$, put 
$$s_{v}=d[k_{v}:\QQ_{p}]+\dim_{F} H^0(k_{v}, V).$$
Then $H^1(k_{v}, V)$ is an $F$-vector space of dimension $2s_{v}$. 
Consider the two subgroups $H^1_{\rm can}(k_{v}, \T)$ and $H^1_{f}(k_{v}, \T)$ of $H^1(k_{v},\T)$, 
defined in \S \ref{LocalConditions}. 
Then $H^1_{\rm can}(k_{v}, \T)/H^1_{f}(k_{v}, \T)$ is a free $\R$-module of rank $s_{v}$.
\end{Lemma}

\begin{proof}
We note that the Euler characteristic of $R\Gamma(k_{v},V)$ is $-2d[k_{v}:\QQ_{p}]$, 
and $\dim_{F} H^0(k_{v}, V)= \dim H^2(k_{v}, V)$ by the local duality. 
Therefore, we have $\dim_{F} H^1(k_{v}, V)=2s_{v}$.
By the definition of $H^1_{f}(k_{v}, T)$, the natural map
$$H^1(k_{v}, T)/H^1_{f}(k_{v}, T) \to H^1(k_{v}, V)/H^1_{f}(k_{v}, V)$$
is injective. 
Since the dimension of the target group is $s_{v}$, $H^1(k_{v}, T)/H^1_{f}(k_{v}, T)$ is 
free of rank $s_{v}$ over $R$. 
The conclusion of this lemma follows from the isomorphism 
$$(H^1(k_{v}, T)/H^1_{f}(k_{v}, T))\otimes \R \simeq H^1_{\rm can}(k_{v}, \T)/H^1_{f}(k_{v}, \T).$$
\end{proof}

In the following, we take and fix a basis of $H^1_{\rm can}(k_{v}, \T)/H^1_{f}(k_{v}, \T)$, namely fix an 
isomorphism 
\begin{equation} \label{IsomP}
H^1_{\rm can}(k_{v}, \T)/H^1_{f}(k_{v}, \T) \simeq \R^{\oplus s_{v}}
\end{equation}
of $\R$-modules.

Recall that $2d=\dim_{F} V$. 
For a Selmer structure $\F$, we denote by $\chi(\F)$ the core rank of $\F$ (\cite{MR} Definition 4.1.11).

\begin{Lemma} \label{CoreRank}
{\rm (1)} 
Put 
$$s=\sum_{v \mid p} s_{v}=d[k:\QQ]+\sum_{v \mid p} \dim_{F} H^0(k_{v}, V).$$
For the canonical Selmer structure $f_{\mathrm{can}}$, we have 
$$\chi(f_{\mathrm{can}})=s.$$
{\rm (2)} For the finite Selmer structure $f$, we have 
$\chi(f)= 0$.
\end{Lemma}

\begin{proof}
(1) We get 
$$\chi(f_{\mathrm{can}})= \sum_{v \mid \infty} \dim_{F}H^0(k_{v}, V)+ \sum_{v \mid p} \dim_{F} H^0(k_{v}, V)$$
by the same method as in Theorem 5.2.15 in \cite{MR} (see also Proposition 2.3.5 in \cite{MR}).
Suppose that $v$ is a real place and $V^{\pm}$ is the $\pm$-eigenspace of the action of the complex conjugation corresponding to $v$.
Then, the existence of the self-duality on $V$ implies that 
$\dim V^{+}=\dim V^{-}$ and $\dim V^{\pm}=\frac{1}{2}\dim V=d$. 
For a complex place, $\dim_{F}H^0(k_{v}, V)=\dim_{F}V=2d$. 
Therefore, we get 
$$\sum_{v \mid \infty} \dim_{F}H^0(k_{v}, V)=d  [k:\QQ].$$
This completes the proof of (1). 

(2) This follows from the definition of the core rank and the local duality (Lemma \ref{LocalDuality}). 
\end{proof}


\begin{Theorem} \label{T1}
The isomorphisms (\ref{IsomP}) for all $p$-adic primes $v$ induce 
a natural isomorphism 
$$\KS(\F[f_{\mathrm{can}}], \T)=\KS_{s}(\F[f_{\mathrm{can}}], \T) \stackrel{\simeq}{\longrightarrow} 
\KSG_0(\F[f],\T)=\KSG(\F[f],\T).
$$
Both sides are free $\R$-modules of rank $1$, where $s$ is defined in Lemma \ref{CoreRank} (1).
\end{Theorem}

\begin{proof}
We use the theory of Stark systems introduced by Mazur and Rubin \cite{MR2}, and 
developed by Burns, Sano, and the second author \cite{BurnsSano}, \cite{BurnsSakamotoSano}.
For any $n \in N(\T)$, we write 
$$C_{n}= \bigoplus_{\ell \mid n} H^1_{/f}(k_{\ell}, \T)= \bigoplus_{\ell \mid n} C_{\ell}.$$

Let $\F$ be a Selmer structure for $\T$, and $r \in \ZZ_{\geq 0}$. 
For any divisor $m$ of $n$, we consider an exact sequence
$$0 \to H^1_{\F^m}(k, \T) \to H^1_{\F^n}(k, \T) \to \bigoplus_{\ell \mid \frac{n}{m}} H^1_{/f}(k_{\ell}, \T)=C_{n/m},$$
which induces by Lemma \ref{L21}
$$\bigcap_{\R}^{r+\nu(n)} H^1_{\F^n}(k, \T) \to 
\bigcap_{\R}^{r+\nu(m)} H^1_{\F^m}(k, \T) \otimes \det C_{n/m},$$
hence induces
$$\bigcap_{\R}^{r+\nu(n)} H^1_{\F^n}(k, \T) \otimes (\det C_{n})^{*}
\to 
\bigcap_{\R}^{r+\nu(m)} H^1_{\F^m}(k, \T) \otimes (\det C_{m})^{*}.$$
 
We define the module of Stark systems $\SSys_{r}(\F, \T)$  by 
$$\SSys_{r}(\F, \T) = \varprojlim_{n \in N(\T)}  
\bigcap_{\R}^{r+\nu(n)} H^1_{\F^n}(k, \T) \otimes (\det C_{n})^{*}$$
where the projective limit is taken with respect to the above maps. 
If $r=\chi(\F)$,
we know by Theorem 6.7 in Mazur and Rubin \cite{MR2} 
that $\SSys_{r}(\F, \T)$ is free of rank $1$ over $\R$ (see also 
Theorem 4.7 in \cite{Sa2018} and Theorem 4.4 in \cite{Sa2024} by the second author):
\begin{equation}
\SSys_{r}(\F, \T) \simeq \R.
\end{equation} 
We note that all the standard results of Kolyvagin systems and of Stark systems remain valid even for $p=3$ 
by using the results in \cite{Sa2024} of the second author.

\vspace{5mm}

Now we consider the Selmer structure $\F[f_{\mathrm{can}}]$. 
Then we know $\chi(\F[f_{\mathrm{can}}])=s$ by Lemma \ref{CoreRank} (1). 
For $n \in N(\T)$, we consider the natural homomorphism 
$$H^1_{(f_{\mathrm{can}})^{n}}(k, \T) \to \bigoplus_{\ell \mid n} H^1_{/{\rm tr}}(k_{\ell},\T)
\simeq \bigoplus_{\ell \mid n}
H^1_{f}(k_{\ell}, \T) \stackrel{\oplus \varphi_{\ell}}{\longrightarrow} 
\bigoplus_{\ell \mid n}
H^1_{/f}(k_{\ell}, \T).$$
Since the kernel of this map is $H^1_{(f_{\mathrm{can}})(n)}(k,\T)$, it induces 
$$
(\phi_{n})^{*}: \bigcap_{\R}^{s+\nu(n)} H^1_{(f_{\mathrm{can}})^{n}}(k, \T)\to 
\bigcap_{\R}^{s} H^1_{(f_{\mathrm{can}})(n)}(k,\T) \otimes \det C_{n},
$$ 
by Lemma \ref{L21} and hence
$$(\phi_{n})^{*}: \SSys_{s}((f_{\mathrm{can}}),\T) \to \bigcap_{\R}^{s}H^1_{(f_{\mathrm{can}})(n)}(k,\T).$$
For any element $\epsilon \in \SSys_{\F[f_{\mathrm{can}}],s}(\T)$, write  
$\kappa_{n}^{(\epsilon)}=(-1)^{\nu(n)}(\phi_{n})^{*}(\epsilon)$. 
Then the system $\{\kappa_{n}^{(\epsilon)}\}$ is a Kolyvagin system for $\F[f_{\mathrm{can}}]$ 
by \cite{MR2} Proposition 12.3 and \cite{BurnsSano} Proposition 4.3. 
Thus we get a homomorphism from $\SSys_{s}(\F[f_{\mathrm{can}}], \T)$ to $\KS_{s}(\F,\T)$,
which sends $\epsilon$ to $(\kappa_{n}^{(\epsilon)})_n$.
We denote it by ${\rm Reg}_{s}$.
After the work of Mazur and Rubin \cite{MR2} \S 12, 
this homomorphism was finally proved to be bijective 
by Burns, Sano and the second author in 
\cite{BurnsSakamotoSano} Theorem 5.2 (i), yielding an isomorphism
$$
{\rm Reg}_{s}: \SSys_{s}(\F[f_{\mathrm{can}}], \T) \stackrel{\simeq}{\longrightarrow} \KS_{s}(\F,\T).
$$
We note that we obtain this isomorphism even for $p=3$, using the method in \cite{Sa2024} by the second author.
Although \cite{Sa2024} treats the case $s=1$, the same argument works for general $s$. 

We also consider the Selmer structure $\F[f]$ and 
%
the module of Stark systems $\SSys_{0}(\F[f], \T)$ for $\F[f]$:
$$\SSys_{\F[f],0}(\T) = \varprojlim_{n \in N(\T)}  
\bigcap_{\R}^{\nu(n)} H^1_{f^n}(k, \T) \otimes (\det C_{n})^{*}.$$
Since $\chi(\F[f])=0$ by Lemma \ref{CoreRank} (2), $\SSys_{\F[f],0}(\T)$ is also 
free of rank $1$ over $\R$. 

The fixed isomorphisms (\ref{IsomP}) induce
$$
H^1_{(f_{\mathrm{can}})^{n}}(k, \T) \to \bigoplus_{v \mid p} H^1_{{\rm can}}(k_{v},\T)/H^1_{f}(k_{v},\T) 
\simeq \R^{\oplus s}.
$$
Since the kernel of this homomorphism is $H^1_{f^{n}}(k, \T)$, we have 
\begin{equation} \label{HomomorphismP}
\bigcap_{\R}^{s+\nu(n)} H^1_{(f_{\mathrm{can}})^{n}}(k, \T)\to 
\bigcap_{\R}^{\nu(n)} H^1_{f^{n}}(k,\T)
\end{equation}
by Lemma \ref{L21}. 
Thus, we have a homomorphism
\begin{equation} \label{Isom2}
{\mathcal E}: \SSys_{s}(\F[f_{\mathrm{can}}],\T) \stackrel{\simeq}{\longrightarrow} \SSys_{0}(\F[f],\T),
\end{equation}
which we denote by ${\mathcal E}$. 
This is bijective. 
In fact, for $n \in N(\T)$ such that $H^1_{(f_{\mathrm{can}})_{n}}(k, \T)=0$, 
we know 
$$\SSys_{s}(\F[f_{\mathrm{can}}],\T) \simeq \bigcap_{\R}^{s+\nu(n)} H^1_{(f_{\mathrm{can}})^n}(k, \T) \otimes (\det C_{n})^{*} $$
and 
$$\SSys_{0}(\F[f],\T) \simeq \bigcap_{\R}^{\nu(n)} H^1_{f^n}(k, \T) \otimes (\det C_{n})^{*} ,$$
(see Theorem 4.7 in \cite{Sa2018}) and the map (\ref{HomomorphismP}) is bijective for such $n$. 

Finally, we define ${\rm Reg}_{0}$ in the same way as ${\rm Reg}_r$. 
For $n\ell \in N(\T)$, we consider a natural homomorphism 
$$H^1_{f^{n\ell}}(k, \T) \to \bigoplus_{r \mid n} H^1_{/{\rm tr}}(k_{r},\T)
\simeq \bigoplus_{r \mid n}
H^1_{f}(k_{r}, \T) \stackrel{\oplus \varphi_{r}}{\longrightarrow} 
\bigoplus_{r \mid n}
H^1_{/f}(k_{r}, \T).$$
The kernel of this map is $H^1_{f(n)^{\ell}}(k,\T)$, so using Lemma \ref{L21}, we get a map
$$
(\phi_{n})^{*}: \bigcap_{\R}^{\nu(n \ell)} H^1_{f^{n\ell}}(k, \T) \otimes \det C_{n \ell}^{*} \to 
H^1_{f(n)^{\ell}}(k,\T) \otimes C_{\ell}^{*}. 
$$ 
We define the regulator homomorphism 
$${\rm Reg}_{0}: \SSys_{0}(\F[f],\T) \stackrel{\simeq}{\longrightarrow} \KSG(\F, \T)$$
as follows. 
Let $\epsilon=(\epsilon_m) \in \SSys_{0}(\F[f],\T)$ where $\epsilon_m \in \bigcap_{\R}^{\nu(m)} H^1_{f^{m}}(k, \T) \otimes \det C_{m}^{*}$. 
The $(n, \ell)$-component of ${\rm Reg}_{0}(\epsilon)$ is 
$(-1)^{\nu(n)}(\phi_{n})^{*}(\epsilon_{n \ell}) \in 
H^1_{f(n)^{\ell}}(k,\T) \otimes C_{\ell}^{*}$.
We know that this is an isomorphism by Theorem 5.5 in \cite{Sa2021} and Theorem 8.5 in \cite{Sa2024} 
by the second author. 
Using the isomorphisms ${\mathcal E}$ in (\ref{Isom2}), ${\rm Reg}_{s}$, ${\rm Reg}_{0}$, 
we obtain an isomorphism 
$${\rm Reg}_{0} \circ {\mathcal E} \circ {\rm Reg}_{s}^{-1}: 
\KS_{s}(\F[f_{\mathrm{can}}], \T) \stackrel{\simeq}{\longrightarrow} \KSG(\F[f],\T).
$$
\end{proof}


\section{The system constructed from modular symbols} \label{EllipticCurves}

\subsection{Modular symbols} \label{RationalEllipticCurve1}

In this section, we assume $k=\QQ$, and consider an elliptic curve $E$ defined over $\QQ$.
Suppose that $N_E$ is the conductor of $E$ and $p$ is a good prime for $E$ (namely $p$ does not divide $N_E$). 
We take $S$ to be the set consisting of the infinite place and the finite places dividing $pN_E$. 
We also assume that 
the Galois representation $G_{\QQ, S} \to \Aut(E[p^\infty])=GL_{2}(\ZZ_{p})$ on $p$-power torsion points is surjective. 

This assumption implies the conditions (H1), (H2), (H3) in \S \ref{sebsectionKolyvaginprimes}. 
In order to show (H3) from the above surjectivity assumption, take the subgroup $H=\{\pm I\}$, 
where $I$ is the identity matrix, of $\Gal(\QQ(T)_{p^{\infty}}/\QQ) \simeq GL_{2}(\ZZ_{p})$. 
Then $H$ is non-trivial and of order prime to $p$, so $H^i(H, T/\pi T)=0$ for $i=0$, $1$, which implies (H3). 

We concretely construct a Kolyvagin system of rank $0$ (of Gauss sum type), whose associated system can be easily computed numerically.
Let $f_{E}(z)$ be the cusp form of weight $2$ corresponding to the 
elliptic curve $E$. 
We consider the modular symbol 
$$\left[\frac{a}{n}\right]={\rm Re}\left( 
2 \pi i \int_{\infty}^{a/n} f_{E}(z) dz \right)/\Omega_{E}^{+}
\in \QQ$$
for $a$, $n \in \ZZ$ 
where $\Omega_{E}^{+}=\int_{E({\RR})} \omega_{E}$ is the 
N\'{e}ron period (which is used for the Birch Swinnerton-Dyer conjecture). 
Since $p$ does not divide $2N_E$ and the Galois action on the $p$-torsion points is irreducible,
$p$ does not divide the Manin constant by Mazur \cite{78Mazur}.
Then the irreducibility of the Galois action on the $p$-torsion points implies that 
$[a/n] \in \ZZ_{p}$ by Stevens (\cite{Stevens}). 
 
We take $R=\ZZ_{p}$, $\pi=p$, so $\R=\ZZ/p^N\ZZ$.
We take $T$ to be the Tate module of $E$, and $\T=T/p^{N}T$. 
Since $k=\QQ$, $P(\T)$ is defined by simple conditions, namely
$$P(\T)=\{\ell \mid \ \mbox{$\ell$ is prime to $N_E$, $\ell \equiv 1$ (mod $p^N$), and 
$E(\FF_{\ell})/p^N \simeq \ZZ/p^N$} \}.$$
Let $\ell$ be a prime in $P(\T)$. 
Fixing a generator $g_{\ell}$ of $\FF_{\ell}^{\times}$, 
we define $\log_{\FF_{\ell}}$ by
\begin{equation} \label{LogFl}
\log_{\FF_{\ell}}: \FF_{\ell}^{\times} \simeq \ZZ/(\ell-1)\ZZ 
\longrightarrow \ZZ/p^N\ZZ=\R
\end{equation}
where the first map is defined by fixing a generator $g_{\ell}$ and 
the second map is 
the natural homomorphism. 

The following analytic quantities were introduced in \cite{Ku6}, \cite{Ku2012}, and 
are named after the first author in papers such as \cite{CKKS}, \cite{ChanHoKim}, \cite{Angurel} etc.
For $n \in N(\T)$, we define
\begin{equation} \label{ModularSymbolDelta}
\deltaK_{n}=\sum_{\stackrel{\scriptstyle a=1}{(a,n)=1}}^{n} 
\left[\frac{a}{n}\right]
\left( \prod_{\ell \mid n} \log_{\FF_{\ell}}(a) \right) \in \R
\end{equation}
Since one can easily compute the modular symbols, these elements $\deltaK_{n}$'s can be easily computed numerically. 

\begin{Theorem} \label{T2}
We denote by $E(\QQ_{p})[p^{\infty}]$ the group of $\QQ_{p}$-rational points of $p$-power order. 
Put $p^h=\#E(\QQ_{p})[p^{\infty}]$. 
For $k=\QQ$, $\R=\ZZ/p^N$, $\T=T_{p}(E)/p^N$,
there is a Kolyvagin system $\{\kappa_{n, \ell}\}_{n, \ell} \in \KSG(\F[f], \T)$ of rank $0$ (of Gauss sum type), 
whose associated system is $\{p^h \deltaK_{n}\}_n$.
\end{Theorem}

\begin{proof}
In our setting, $s=1$, where $s$ was defined in Theorem \ref{T1}.
Also, concerning the isomorphism (\ref{IsomP}), we can take an isomorphism 
$$(\exp^{*})': H^1_{\rm can}(\QQ_{p}, \T)/H^1_{f}(\QQ_{p}, \T) \stackrel{\simeq}{\longrightarrow} \R
$$
which is a modification of the dual exponential map of Bloch and Kato \cite{BlochKato} as follows.
For the invariant differential $\omega_{E}$ of $E$, and the dual exponential map
$\exp^{*}: H^1(\QQ_{p}, T) \to \QQ_{p}\omega_{E}$, 
we define 
$$(\exp^{*})'(x)= p\#E(\QQ_{p})_{\rm tors}\exp^{*}(x)/(\#E(\FF_{p})\omega_{E});$$
then it induces the above isomorphism (cf. \cite{ChanHoKim} Lemma 3.3).
We note that we do not use a splitting of a certain exact sequence as in \cite{ChanHoKim}, but are using a natural map. 

We get by Theorem \ref{T1} an explicit isomorphism 
$$\KS_1(\F[f_{\mathrm{can}}], \T) \stackrel{\simeq}{\longrightarrow} \KSG(\F[f], \T),$$
using the above $(\exp^{*})'$. 
Let $\{\kappa^{\rm Kato}_n\}$ be the Kolyvagin system constructed from Kato's Euler system 
\cite{Kato}. 
We denote by $\{\kappa_{n, \ell}\}$ the image in $\KSG(\F[f], \T)$. 
We will show 
$$
\partial_{\ell}(\kappa_{n, \ell})=-(\exp^{*})'(\kappa_{n}^{\rm Kato}).
$$
To shorten the notation, we write $H^1_{*}$ for $H^1_{*}(\QQ, \T)$ for $*=f$, $f_{\mathrm{can}}$, $f(n)$, etc.  
Calculating step by step from the definitions of the maps, we know that the diagram
$$
{\small
\begin{CD}
\bigcap_{\R}^{1+\nu(n\ell)} H^1_{(f_{\mathrm{can}})^{n\ell}} \otimes (\det C_{n\ell})^{*} @>
\partial_{\ell}^{*}>> \bigcap_{\R}^{1+\nu(n)} H^1_{(f_{\mathrm{can}})^{n}} \otimes (\det C_n)^{*} @>
(-1)^{\nu(n)}\phi_{n}^{*}
>> 
H^1_{f_{\mathrm{can}}(n)} \\
@V{((\exp^{*})')^{*}}VV @. @VV{(\exp^{*})'}V \\
\bigcap_{\R}^{\nu(n\ell)} H^1_{f^{n\ell}} \otimes (\det C_{n\ell})^{*} @>
(-1)^{\nu(n)}\phi_{n}^{*}>>
 H^1_{f(n)^{\ell}} \otimes (C_{\ell})^{*} @>
\partial_{\ell}^{*}>> \R
\end{CD}}
$$
is anticommutative.
This shows that $\partial_{\ell}(\kappa_{n, \ell})=-(\exp^{*})'(\kappa_{n}^{\rm Kato})$ holds.

Then by the computation of Kim \cite{ChanHoKim} Theorem 3.11 of $(\exp^{*})'(\kappa_{n}^{\rm Kato})$,  
there is $u \in \ZZ_{p}^{\times}$ such that for any $n \ell \in N(\T)$  
\begin{equation} \label{ChanHo}
\partial_{\ell}(\kappa_{n, \ell})=-(\exp^{*})'(\kappa_{n}^{\rm Kato})=up^h \deltaK_{n}
\end{equation}
holds (see also \cite{Ku6} \S 7.5).
Replacing $\kappa_{n, \ell}$ with $u^{-1}\kappa_{n, \ell}$, we get the conclusion. 
\end{proof}

\begin{Remark} \label{NewRemarkOnOldResults}
\begin{rm}
We believe that there exists a Kolyvagin system $\{\kappa_{n, \ell}^{\rm Ku}\}_{n, \ell}$ whose associated system is 
$\{\deltaK_{n}\}_n$.
Consider $T/p^{N+h}$ and suppose that $\{\kappa_{n, \ell}\}_{n, \ell}$ is the Kolyvagin system in $\KSG(\F[f], T/p^{N+h})$,
whose associated system is $\{p^h \deltaK_{n}\}_n$, constructed in Theorem \ref{T2}.
Take a system $\{\kappa^b_{n, \ell}\}_{n, \ell}$, which is a basis of $\KSG(\F[f], T/p^{N+h})$, $c \in \R=\ZZ_{p}$, and write 
$\{\kappa_{n, \ell}\}_{n, \ell}=c\{\kappa^b_{n, \ell}\}_{n, \ell}$.
Then we can show that $p^h$ divides $c$, and $cp^{-h}\kappa^b_{n, \ell}$ is well defined as an element in $H^1_{f(n)^{\ell}}(\QQ, T/p^{N})$.
In this way, for any $n \ell \in \N(T/p^{N+h})$, we can define the system $\{\kappa_{n, \ell}^{\rm Ku}\}_{n,\ell}$ as $\{cp^{-h}\kappa^b_{n, \ell}\}_{n,\ell}$, whose associated system is  $\{\deltaK_{n}\}_n$.
We also expect that $\kappa_{n, \ell}^{\rm Ku}$ can be defined for {\it any} $n \ell \in \N(T/p^{N})$ (see also Example 2 in \ref{SelmerrankandReductionmaps}).
We will come back to this problem in a forthcoming paper.
\end{rm}
\end{Remark}

To proceed further, we have to introduce the cyclotomic Iwasawa main conjecture.
Let $\QQ_{\infty}/\QQ$ be the cyclotomic $\ZZ_{p}$-extension, $\Gamma=\Gal(\QQ_{\infty}/\QQ)$, 
and $\Lambda=\ZZ_{p}[[\Gamma]]$.
Put ${\bf T}=T \otimes_{\ZZ_{p}} \Lambda$ where the $G_{\QQ,S}$-action on $\Lambda$ is given by the inverse of 
the character $G_{\QQ,S} \to \Gamma \hookrightarrow \Lambda^{\times}$.
Let ${\bf z}_S \in H^1(G_{\QQ,S}, {\bf T})$ be Kato's zeta element. 
We do not explain it in detail, but just mention that the image of ${\bf z}_S$ under the map
$H^1(G_{\QQ,S}, {\bf T}) \to H^1(G_{\QQ,S}, T) \to H^1(\QQ_{p}, T) \to \QQ_{p}$ is 
$L_S(E,1)/\Omega_{E}^+$ where the last map is $x \mapsto \exp^{*}(x)/\omega_{E}$ and 
$L_S(E,s)$ is the $S$-truncated $L$-function. 
Then the cyclotomic main conjecture asserts that 
the characteristic ideal of the $\Lambda$-module $H^1(G_{\QQ,S}, {\bf T})/\Lambda{\bf z}_S$ 
coincides with that of $H^2(G_{\QQ,S}, {\bf T})$.
Through many significant contributions, this conjecture is now known to hold in most cases. 
If $p$ is ordinary, this is Mazur's conjecture, and after the celebrated work by Kato and Skinner-Urban, 
it is now proven by Burungale, Castella and Skinner in \cite{BCS25} at least for $p>3$ in our setting.
(Even for $p=3$, the method in \cite{CLW26} should work.)
If $p$ is supersingular, this is a conjecture by Kato and Perrin-Riou, and 
proven by Burungale, Skinner, Tian, and Wan in \cite{BSTW24} if $a_p=p+1-\#E(\FF_{p})=0$ and $N_E$ is squarefree. 
Furthermore, the condition on $a_p$ is recently removed by Castella, Liu, and Wan in \cite{CLW26}, and 
the condition on $N_E$ is weakened to the requirement that there is a prime 
dividing $N_E$ that ramifies in $\QQ(E[p])/\QQ$.

The following theorem was a conjecture by Chan-Ho Kim (\cite{ChanHoKim} Conjecture 1.9), and proved by 
Castella and Sano (\cite{CastellaSano} Theorem A) after the work by 
Burungale, Castella, Grossi, and Skinner \cite{BCGS26}. 

\begin{Theorem} (Castella and Sano \cite{CastellaSano} Theorem A) \label{T3} 
Let $\Tam_{E}=\prod_{\ell \mid N_{E}}(E(\QQ_{\ell}):E^0(\QQ_{\ell}))$ be the Tamagawa factor, and 
take $N$ such that $N > \ord_p \Tam_E + h$
where $h$ is as in Theorem \ref{T2}. 
Then we have $\ord_{p} \delta_{n}^{\rm Ku} \geq \ord_{p} \Tam_E$ for any $n \in \N(\T)$.
Also, there exists $n \in \N(\T)$ such that 
$$\ord_{p} \delta_{n}^{\rm Ku}=\ord_{p} \Tam_E$$
if and only if the cyclotomic main conjecture for $E$ holds true. 
\end{Theorem}

\begin{Remark} \label{Remark33}
\begin{rm}
(1) Strictly speaking, Castella and Sano assume $p \geq 5$. 
However, their method works for $p=3$, too.
In fact, the theory of Kolyvagin systems they used works well even for $p=3$ by the result of the second author \cite{Sa2024}, and 
the formula of $\exp^{*}(\kappa_n^{\rm Kato})$ by Chan-Ho Kim (Theorem 3.11 in \cite{ChanHoKim}) also holds even for $p=3$ 
(see the comment before Proposition 2.2 in his paper \cite{ChanHoKim}).  
Therefore, we obtain Theorem \ref{T3} for $p \geq 3$.
The method we explain below in (4) works for $p \geq 3$, too.\\
(2) For $m \geq 1$, consider the Kolyvagin system $\kappa(m)=\{\kappa_{n, \ell}\}_{n\ell \in \N(T/p^{m})}$ in $\KSG(\F[f], T/p^{m})$,
whose associated system is $\{p^h \deltaK_{n}\}_{n \in \N(T/p^{m})}$, as in Theorem \ref{T2}.
Then $\kappa(m)$ forms a projective system.
Take a basis $\kappa^{b}=(\{\kappa^b_{n, \ell})_{n\ell\in \N(T/p^{m}) })_{m}$ of 
$$\KSG(\F[f], T):=\varprojlim \KSG(\F[f], T/p^{m}) \simeq \ZZ_{p},$$
and write $(\kappa(m))_m=c\kappa^{b}$ 
for some $c \in \ZZ_{p}$ (as in Remark \ref{NewRemarkOnOldResults}). 
This means that  
\begin{equation} \label{ConstructionKappa1}
\kappa_{n, \ell}=c\kappa^b_{n, \ell}
\end{equation}
for any $n\ell \in \N(T/p^m)$ and for any $m \geq 1$. 
Assuming the cyclotomic main conjecture, we can determine $\ord_{p}(c)$.
In fact, the equations (\ref{ChanHo}), (\ref{ConstructionKappa1}) and Theorem \ref{T3} imply that 
\begin{equation} \label{ValuationC}
\ord_{p}(c)=\ord_p \Tam_E + h
\end{equation}
since there is $m \in \N(\T)$ such that $\delta_{\ell}(\kappa_{m,\ell}^b)=\delta_m^b$ is a unit. \\
(3) The implication from the condition on $\ord_{p} \delta_{n}^{\rm Ku}$ to the cyclotomic main conjecture 
is a generalization of a theorem of C.-H. Kim, M. Kim and Sun \cite{CKKS}.  \\
(4) In our companion paper \cite{KuSa2026}, we give another proof of Theorem \ref{T3}.
In fact, we prove that the cokernel of the homomorphism from the module of Euler systems for $T$ to 
the module ${\rm KS}_1(\F(f_{\mathrm{can}}), T/p^N)$ of Kolyvagin systems with $N > h+t$ is of order $p^{h+t}$ where $t=\ord_{p} \Tam_E$. 
Also, we show that the module of the Euler systems is generated by Kato's zeta element if and only if 
the cyclotomic main conjecture holds. 
Therefore, if the cyclotomic main conjecture holds, we get the equality (\ref{ValuationC}), which implies by (\ref{ChanHo}) the existence of $n \in N(\T)$ such that 
$\ord_{p} \delta_{n}^{\rm Ku}=\ord_{p} \Tam_E$.
This argument is reversible, and hence we get Theorem \ref{T3}.
See \cite{KuSa2026} Theorem 1.4.

\end{rm}
\end{Remark}

\subsection{Selmer rank and the reduction maps on $p$-Selmer groups} \label{SelmerrankandReductionmaps}

Let $E$, $\T=T/p^N$, $P(\T)$ be as in the previous subsection. 

In this subsection, we study the classical $p$-Selmer group 
$$\Sel(\QQ,E[p])=H^1_{f}(\QQ, T/p),$$
which sits in an exact sequence
$$0 \to E(\QQ)/p \to \Sel(\QQ,E[p]) \to \sha(E/\QQ)[p] \to 0$$
where $\sha(E/\QQ)[p]$ is the $p$-torsion subgroup of the Tate-Shafarevich group $\sha(E/\QQ)$.

For an element $a \in \R=\ZZ/p^N$, we define $\ord_{p}(a) \in \{0,1,...N-1, \infty\}$ by 
$\ord_{p}(0)=\infty$, and $\ord_{p}(a)=\ord_{p}(\tilde{a})$ if $a \neq 0$ in $\ZZ/p^N$ where $\tilde{a}$ is a lifting of $a$ to 
$\ZZ$, and the right-hand side is the usual normalized $p$-adic valuation of $\ZZ$.  

In the following, we take 
\begin{equation} \label{Tam}
N > \ord_{p} \Tam_E + h.
\end{equation}

We give a modified definition of the notion of $\delta$-minimality (cf. \cite{Ku2012} \S 1),
 taking $\Tam_E$ into account. 
We say $n \in \N(T/p^N)$ is $\delta$-minimal if and only if 
$\ord_{p} \delta^{\rm Ku}_n = \ord_{p} \Tam_E$, and $\ord_{p} \delta^{\rm Ku}_d > \ord_{p} \Tam_E$ for any proper divisor $d$ of $n$.
By Theorem \ref{T3}, if the cyclotomic main conjecture holds, then a $\delta$-minimal $n$ in $\N(T/p^N)$ certainly exists.   
We denote by $s(E,p)$ the Selmer rank for $E$ and $p$, namely 
$$s(E,p)=\dim_{\FF_{p}} H^1_{f}(\QQ, E[p])=\dim_{\FF_{p}} \Sel(\QQ, E[p]).$$

Conjecture 2 in \cite{Ku2012} on $s(E,p)$ was proved by the second author in \cite{Sa2022} and by Chan-Ho Kim in \cite{ChanHoKim}.
The following theorem is a generalization of Conjecture 2 in \cite{Ku2012}.

\begin{Theorem} \label{T4}
Take $N$ as in (\ref{Tam}).
Then for any $\delta$-minimal $n \in \N(\T)$, we have 
$$s(E,p)=\nu(n).$$
\end{Theorem}

We give a proof of this theorem in the next subsection. 

\begin{Remark} 
\begin{rm}
(1) As we have seen in Theorem \ref{T3}, the cyclotomic main conjecture implies the existence of $n \in \N(\T)$ such that 
$\ord_{p} \delta^{\rm Ku}_n = \ord_{p} \Tam_E$. 
Once we find such $n \in \N(\T)$, then we can find a $\delta$-minimal $n'$ among the divisors of $n$.
Therefore, Theorem \ref{T4}  gives an algorithm to determine $s(E,p)$. \\
(2) Let $\epsilon=\pm 1$ be the root number of $E$. 
If $\epsilon \neq (-1)^{\nu(n)}$, then we know that $\delta^{\rm Ku}_n=0$ 
by the functional equation (1.6.2) in \cite{MT}. 
Since the existence of the $\delta$-minimal $n$ is guaranteed by the cyclotomic main conjecture, Theorem \ref{T4} implies the $p$-parity conjecture $\epsilon= (-1)^{\nu(n)}$, provided we assume, at least, the cyclotomic main conjecture.\\
(3) Theorem \ref{T4} also says that $\nu(n)$ does not depend on the choice of $\delta$-minimal $n$. 
This phenomenon is specific to self-dual Galois representations. 
An analogous result never holds for ideal class groups (see \cite{Ku2021} \S 3).
\end{rm}
\end{Remark}

\vspace{5mm}

As in \cite{Ku2021} \S 1.3 by the first author, for any $n \in \N(T/p^N)$ we consider a natural homomorphism
$$r_{n}: \Sel(\QQ,E[p]) \to \bigoplus_{\ell \mid n} E(\QQ_{\ell})/p \simeq 
\bigoplus_{\ell \mid n} E(\FF_{\ell})/p \simeq \FF_{p}^{\oplus \nu(n)},$$
where we used $H^1_{f}(\QQ_{\ell}, E[p]) \simeq E(\QQ_{p})/p \simeq E(\FF_{\ell})/p \simeq \FF_{p}$ 
for $\ell$ dividing $n$. 
We note that $r_{n}$ is an extension to the Selmer group of the map 
$E(\QQ)/p \to \bigoplus_{\ell \mid n} E(\FF_{\ell})/p$ whose components are natural reduction maps for each $\ell$.
We will show that the element $\delta_n^{\rm Ku}$ controls $r_n$ in the following sense. 
   
\begin{Theorem} \label{T5}
Take $N$ as in (\ref{Tam}), and assume that the cyclotomic main conjecture holds.
Suppose that $n \in \N(\T)$ satisfies $\nu(n)=s(E,p)$. 
Then 
$$r_{n}: \Sel(\QQ,E[p]) \to \bigoplus_{\ell \mid n} E(\FF_{\ell})/p \simeq \FF_{p}^{\oplus \nu(n)}$$
is bijective if and only if 
$$\ord_{p} \delta^{\rm Ku}_n = \ord_{p} \Tam_E .$$
 \end{Theorem}

The proof will be given in the next subsection.
The validity of the ``only if" direction is a phenomenon specific to self-dual Galois representations.

\vspace{5mm}

\noindent {\bf Examples}\\
{\bf 1.} As an example satisfying $\ord_p \Tam_E>0$, we consider $E: y^2+xy+y=x^3-x^2-12x+15$. 
Then, $N_{E}=142$ and ${\rm Tam}_E=9$. 
We take $p=3$ and $N=3$.
This curve satisfies all the conditions, including the surjectivity of the action on $E[3^{\infty}]$.
The Mordell-Weil rank of $E$ is $1$, and $E(\QQ) \simeq \ZZ$ is generated  by the point $(1,1)$, and $\sha(E)[3]=0$. 
Therefore, $r_{\ell}$ is the natural map $E(\QQ)/p \to E(\FF_{\ell})/p$, and its computation is easy. 
By some computations, we get 
$$P(E[27])=\{433, 1459, 4159, 7723, 13339,  15661,  20143,  28027,...\}.$$
For each prime $\ell$ in the tables we take the least positive primitive root modulo $\ell$ and represent its discrete logarithms by the integers $0$,$1$,..,$\ell-2$. 
The row labeled $\deltaK_{\ell}$ records the resulting integer lift, computed with the real period $\Omega_{E}^+$ of \S \ref{RationalEllipticCurve1}. 
In the valuation row, $\infty$ means that its reduction modulo $p^N$ is zero. 

\vspace{5mm}

{\small
\begin{tabular}{c|cccccccc} \hline
$\ell$ & 433 & 1459 & 4159 & 7723 & 13339 & 15661& 20143 & 28027 \\ \hline
$\deltaK_{\ell}$ & -108 & -2601 & -5616 & -142587 & -329382 & 122526 & 162342 &-601956\\ \hline
$\ord_{p}\deltaK_{\ell}$ & $\infty$ & 2 & $\infty$ & $\infty$ & 2 & $\infty$ & 2 & 2 \\ \hline
$r_{\ell}$ & {\scriptsize zero} & bij & {\scriptsize zero}
& {\scriptsize zero} & bij & {\scriptsize zero} & bij & bij  \\ \hline
\end{tabular}
} \\[3mm]
As this table illustrates, the numerical data are in complete agreement with Theorem \ref{T5}.

\vspace{5mm}

\noindent {\bf 2.} 
As we mentioned in Remark \ref{NewRemarkOnOldResults}, 
we expect the existence of a Kolyvagin system $\{\kappa_{n,\ell}^{\rm Ku}\}_{n, \ell}$ 
whose associated system is $\{\deltaK_n\}_n$ for any $n \ell \in \N(\T)$.
The following example treats the case $E(\QQ_{p})[p] \neq 0$, which suggests 
that the condition (\ref{Tam}) can be weakened to $N > \ord_{p} \Tam_E$ in Theorem \ref{T5}, and which 
supports our expectation. 

We consider $E: y^2=x^3+x^2-1$. 
For this curve, $N_{E}=368$, ${\rm Tam}_E=1$, $\sha(E/\QQ)[3]=0$, $E(\QQ_{3})[3] \simeq \ZZ/3\ZZ$, 
$\rank E(\QQ)=1$, $E(\QQ) \simeq \ZZ$ is generated by the point $(1,1)$, 
and the action on $E[3^{\infty}]$ is surjective. 
We take $p=3$ and $N=1$.
In this example, $h=\ord_{3} \#E(\QQ_{3})[3^{\infty}]=1$.
Now $P(E[3])$ can be computed as
$$P(E[3])=\{37, 61, 103, 163, 199, 241, 271, 277, 313, 331, 337, 397,...\}.$$
The following table is constructed in the same manner as in Example 1.

\vspace{5mm}

{\small
\begin{tabular}{c|cccccccccccc} \hline
$\ell$ & 37 & 61 & 103 & 163 & 199 & 241 & 271 & 277 & 313 & 331 & 337 & 397\\ \hline
$\deltaK_{\ell}$ & -29 & -116 & 140 & -423 & 266 &-299 & -479 &-198 & -764 & 1881 & -24 &450 \\ \hline
$\ord_{p}\deltaK_{\ell}$ &0 & 0 & 0 & $\infty$ & 0 & 0 & 0 &  $\infty$ & 0 &  $\infty$ &  $\infty$ & $\infty$  \\ \hline
$r_{\ell}$ & bij & bij & bij& {\scriptsize zero} & bij & bij& bij& {\scriptsize zero}
& bij & {\scriptsize zero}  & {\scriptsize zero} &  {\scriptsize zero}  \\ \hline
\end{tabular}
}\\[3mm]
As can be seen from this table, even for $N=h$, the map $r_{\ell}$ is bijective if and only if 
$\ord_3 \deltaK_{\ell}= \ord_3 \Tam_E$, at least for $\ell$ in this range.
This supports our expectation.


\subsection{Proof of Theorems \ref{T4}, \ref{T5}}

\begin{Lemma} \label{InjectivityLemma2}
Suppose that $n \in \N(\T)$ satisfies $\ord_{p} \delta^{\rm Ku}_n = \ord_{p} \Tam_E$.
Then $r_{n}: \Sel(\QQ,E[p]) \to \bigoplus_{\ell \mid n} E(\FF_{\ell})/p$ is injective.
\end{Lemma}

\begin{proof}
One can prove this lemma by the argument in \cite{Ku2021} Theorem 2.1, which uses Kolyvagin systems $\kappa_{n,\ell}$ directly, but we give here a different simple proof. 
First of all, $\ord_{p} \delta^{\rm Ku}_n = \ord_{p} \Tam_E$ implies the cyclotomic main conjecture by 
Theorem \ref{T3}.
Let $\{\kappa_{n, \ell}^b\}$ be a basis of the module of Kolyvagin systems $\KSG(\F[f],\T)$ and 
$\{\delta_n^b\}$ the associated system.
Then, under the cyclotomic main conjecture, we get the equivalence 
\begin{equation} \label{EquivalenceDeltab}
\ord_{p} \delta^{\rm Ku}_n = \ord_{p} \Tam_E \Longleftrightarrow \delta_{n}^b \ \mbox{is a unit.}
\end{equation}
In fact, (\ref{ConstructionKappa1}) implies $p^t \deltaK_n = c\delta_{n}^b$, and hence 
$\ord_{p}(c)$ given by (\ref{ValuationC}) implies the above equivalence. 
Since we have $\Fitt H^1_{f(n)}(\QQ,E[p])=(\delta_n^b)$ by the second author \cite{Sa2021} Theorem 5.8 (i), 
we obtain $H^1_{f(n)}(\QQ,E[p])=0$. 
This implies that 
\begin{eqnarray*}
H^1_{f^n}(\QQ, E[p]) &\to &\bigoplus_{\ell \mid n} H^1(\QQ_{\ell}, E[p])/H^1_{\rm tr}(\QQ_{\ell}, E[p])\\
&&\simeq \bigoplus_{\ell \mid n} H^1_f(\QQ_{\ell}, E[p])
\simeq \bigoplus_{\ell \mid n} E(\FF_{\ell})/p
\end{eqnarray*}
is injective. 
Since $r_n$ is the restriction of the above map to $H^1_f(\QQ, E[p])=\Sel(\QQ, E[p])$, $r_{n}$ is injective. 
\end{proof}

Now we prove Theorem \ref{T5}. 
Suppose that $\nu(n)=s(E,p)$.
First, assume that $\ord_{p} \delta^{\rm Ku}_n = \ord_{p} \Tam_E$.
Then by Lemma \ref{InjectivityLemma2}, $r_n$ is injective. 
Since $\nu(n)=s(E,p)$ means that the domain and the codomain have the same dimension, 
$r_n$ is bijective. 

Next, assume that $r_n$ is bijective. 
By the global duality and the above isomorphism 
$H^1_{/\rm tr}(\QQ_{\ell}, E[p]) \simeq E(\FF_{\ell})/p$ for each $\ell \mid n$, we have an exact sequence 
$$H^1_{f^n}(\QQ, E[p]) \to \bigoplus_{\ell \mid n} E(\FF_{\ell})/p \to H^1_{f(n)}(\QQ,E[p])^{\vee} 
\to H^1_{f_n}(\QQ,E[p])^{\vee} \to 0
$$
Since the surjectivity of $r_n$ implies that of the first map, we have 
$$H^1_{f(n)}(\QQ,E[p])=H^1_{f_n}(\QQ,E[p]).$$
But $H^1_{f_n}(\QQ,E[p])$ is nothing but the kernel of $r_n$. 
Therefore, the injectivity of $r_n$ shows that $H^1_{f_n}(\QQ,E[p])=0$, hence $H^1_{f(n)}(\QQ,E[p])=0$. 
By \cite{Sa2021} Theorem 5.8 (i), $p$ does not divide $\delta_n^b$. 
Thus (\ref{EquivalenceDeltab}) implies that $\ord_{p} \delta^{\rm Ku}_n = \ord_{p} \Tam_E$. 
This completes the proof of Theorem \ref{T5}.  

\vspace{5mm}

Next we prove Theorem \ref{T4}. 
Suppose that $n$ is $\delta$-minimal. 
We first note that the cyclotomic main conjecture holds by Theorem \ref{T3}. 
Put $s=s(E,p)$. 
Since $\ord_{p} \delta^{\rm Ku}_n = \ord_{p} \Tam_E$, $r_n$ is injective by Lemma \ref{InjectivityLemma2}.
This means that there is a nonzero $s$-minor of the matrix corresponding to the $\FF_{p}$-linear map $r_n$. 
It follows that there is $n'$ dividing $n$ such that $r_{n'}$ is bijective. 
If $n'<n$, by the definition of $\delta$-minimality, we would have $\ord_{p} \delta^{\rm Ku}_{n'} > \ord_{p} \Tam_E$.
But this contradicts Theorem \ref{T5}. 
Therefore, we must have $n'=n$. 
Since $r_n$ is bijective, we obtain $s=\nu(n)$.
This completes the proof of Theorem \ref{T4}.

\subsection{Structure theorem for Selmer groups} \label{StructuretheoremSelmergroups}

Put
$\Sel(\QQ, E[p^{\infty}])=\varinjlim H^1_{f}(\QQ, E[p^n])$.
So we have the usual exact sequence
$$0 \to E(\QQ) \otimes \QQ_{p}/\ZZ_{p} \to \Sel(\QQ, E[p^{\infty}]) \to \sha(E/\QQ)[p^{\infty}] \to 0.$$

In this subsection we state and prove the structure theorem for the Selmer group 
$\Sel(\QQ,E[p^{\infty}])$, using the general structure theorem, which we will prove in the next section. 
We denote by $\mathcal S$ the Pontryagin dual of $\Sel(\QQ,E[p^{\infty}])$, and write
$${\mathcal S} = \Sel(\QQ,E[p^{\infty}])^{\vee} \simeq \ZZ_{p}^{\oplus r} \oplus {\mathcal S}_{\rm tors}$$
where ${\mathcal S}_{\rm tors}$ is the torsion part of ${\mathcal S}$.
We also put 
$$s=s(E,p)=\dim_{\FF_{p}}{\mathcal S} \otimes \ZZ/p\ZZ=\dim_{\FF_{p}} \Sel(\QQ, E[p]).$$ 

In this subsection we take $N$ such that $N> \ord_{p} \Tam_E + h+ \ord_{p} \# {\mathcal S}_{\rm tors}$.
We put $\T=T/p^N$ and use the same notation as in the previous subsections.

\begin{Theorem} \label{StructureTheorem}
Suppose that $n \in \N(\T)$ satisfies $\ord_{p} \delta^{\rm Ku}_n =\ord_{p} \Tam_E$, and 
$\ord_{p} \delta^{\rm Ku}_d > \ord_{p} \Tam_E$ for any proper divisor $d$ of $n$. 
For any integer $i$ such that $r \leq i \leq s$, we write $(p^{n_{i}})$ with $n_i \in \{0,1,...,N-1, \infty\}$ for the ideal generated by 
$\delta^{\rm Ku}_d$ for all $d$ dividing $n$ such that $\nu(d)=i$. 
We assume that the cyclotomic main conjecture holds.
Then we have $s=\nu(n)$ and the structure of ${\mathcal S}$ is given by 
$${\mathcal S}\simeq \ZZ_{p}^{\oplus r} \oplus \bigoplus_{{i=r} \atop{i \equiv r  {\rm (mod 2)}}}^{s-2} (\ZZ_{p}/p^{\frac{n_i-n_{i+2}}{2}})^{\oplus 2}.$$
Namely, ${\mathcal S}_{\rm tors}$ is isomorphic to $\displaystyle{\bigoplus_{{i=r}\atop{i \equiv r  {\rm (mod 2)}}}^{s-2} (\ZZ_{p}/p^{\frac{n_i-n_{i+2}}{2}})^{\oplus 2}}$. 
Here, if $s-2 <r$, we regard 
$\displaystyle{\bigoplus_{{i=r}\atop{i \equiv r  {\rm (mod 2)}}}^{s-2} (\ZZ_{p}/p^{\frac{n_i-n_{i+2}}{2}})^{\oplus 2}}$
as $0$.
\end{Theorem}

\begin{Remark}
\begin{rm}
As we mentioned in Introduction, the main novelty and most surprising aspect of this theorem is that 
the structure is determined by a finite number of elements $\{\delta_d^{\rm Ku}\}_{d \mid n}$. 
\end{rm}
\end{Remark}

We note that if $i=s$, then the ideal $(p^{n_s})$ is generated by $\delta^{\rm Ku}_n$, so $n_{s}=\ord_{p} \Tam_E$ by our assumption on $n$. 

\vspace{5mm}

\begin{proof}
We will prove Theorem \ref{StructureTheorem}, using Theorem \ref{AlgebraicStructureTheorem} in the next section.  
Suppose that $\{\kappa_{m, \ell}^b\}$ is a basis of the module of Kolyvagin systems $\KSG(\F[f],\T)$ and 
$\{\delta_m^b\}$ is the associated system as in Remark \ref{NewRemarkOnOldResults}.
By Theorem \ref{T3} and Remark \ref{Remark33} (2), 
there is $u \in \R^{\times}$ such that $\delta_{m}^{\rm Ku}=u \Tam_E \delta_m^b$ for all $m \in \N(\T)$. 
Therefore, the condition on $n$ implies that $p$ does not divide $\delta_n^b$. 
Hence, we can apply Theorem \ref{AlgebraicStructureTheorem} to get $s=\nu(n)$,
and 
$${\mathcal S}\simeq \ZZ_{p}^{\oplus r} \oplus \bigoplus_{i=r \atop{i \equiv r {\rm (mod 2)}} }^{s-2} \ZZ_{p}/(p^{\frac{n'_i-n'_{i+2}}{2}})^{\oplus 2}.$$
where $(p^{n'_{i}})$ is the ideal generated by $\delta^b_d$ for all $d$ dividing $n$ such that $\nu(d)=i$.
Since $n_i=n'_i+ \ord_{p} \Tam_E$ for all $i$ such that $r \leq i \leq s$ with $r \equiv i$ (mod $2$), we have 
$ n_i-n_{i+2}=n'_i-n'_{i+2}$ for all $i=r$, $r+2$,...,$s-2$. 
This completes the proof of Theorem \ref{StructureTheorem}.
\end{proof}


\section{Algebraic structure theorem}

\subsection{Statement of the structure theorem}

In this subsection, we state our general structure theorem.

Let $V$, $T$ be as in \S \ref{SubsectionSelf-DualRep}.
We put $A=V/T$, and $H^1_f(k,A)=\varinjlim H^1_f(k, T/\pi^n)$. 
We write its Pontryagin dual as 
$$H^1_f(k,A)^{\vee} \simeq R^{\oplus r} \oplus (H^1_f)_{\rm tors}$$
where $ (H^1_f)_{\rm tors}$ is the torsion part of $H^1_f(k,A)^{\vee}$. 
Take $N \in \ZZ_{>0}$ such that $N> \length_R  (H^1_f)_{\rm tors}$. 
We put $\R=R/\pi^N$ and $\T=T/\pi^N$ as in \S \ref{SubsectionSelf-DualRep}, and 
suppose that $\{\kappa_{m, \ell}^b\}$ is a basis of the module of Kolyvagin systems $\KSG(\F[f],\T)$ and 
$\{\delta_m^b\}$ is the associated system as in the proof of Theorem \ref{T2}.
We also denote by $s$ the $\pi$-rank of $H^1_f(k,A)^{\vee}$, namely 
$s=\dim_{R/(\pi)} H^1_f(k,A)^{\vee} \otimes R/(\pi)$.

Since there is $a \in \N(\T)$ satisfying $\delta_a^b \not \equiv 0$ {\rm (mod $\pi$)}, 
we can take a divisor $n$ of $a$ such that $\delta_n^b \not \equiv 0$ {\rm (mod $\pi$)} and 
$\delta_d^b \equiv 0$ {\rm (mod $\pi$)} for all proper divisors $d$ of $n$. 
The following theorem is the main theorem in this section. 

\begin{Theorem} \label{AlgebraicStructureTheorem}
Suppose that $n \in \N(\T)$ satisfies $\delta_n^b \not \equiv 0$ {\rm (mod $\pi$)} and 
$\delta_d^b \equiv 0$ {\rm (mod $\pi$)} for all proper divisors $d$ of $n$. \\
{\rm (1)} 
For any $i \in \ZZ$ such that $i \equiv r$ {\rm (mod 2)} and $0 \leq i \leq s$, we have 
$$\Fitt_{\R,i} H^1_{f}(k, \T)=(\{\delta_d^b \mid \ \mbox{$d \in \N(\T)$ is a divisor of $n$ with $\nu(d)=i$} \})$$
where $\Fitt_{\R,i} H^1_{f}(k, \T)$ is the $i$-th higher Fitting ideal of $H^1_{f}(k, \T)$.
We also have $s = \nu(n)$.
\\
{\rm (2)}
We denote by $(\pi^{n_{i}})$ the ideal on the right-hand side of the above equation 
(namely, $(\pi^{n_{i}})$ is the ideal generated by $\delta_d^b$ such that $d \mid n$ and $\nu(d)=i$)
with  $n_i \in \{0,1,...,N-1,\infty\}$ (where we regard $\pi^{\infty}$ as $0$). 
Then we have $n_0=n_1=...=n_{r-1}=\infty$, $n_r \in \ZZ_{\geq 0}$, and $n_s=0$. 
If $s > r$, we have an isomorphism 
$$H^1_{f}(k, A)^{\vee} \simeq R^{\oplus r} \oplus \bigoplus_{{i=r} \atop{i \equiv r {\rm (mod 2)}} }^{s-2} (R/(\pi^{\frac{n_i-n_{i+2}}{2}}))^{\oplus 2}.$$
Namely, $(H^1_f)_{\rm tors}$ is isomorphic to $\displaystyle{\bigoplus_{{i=r} \atop{i \equiv r {\rm (mod 2)}} }^{s-2} (R/(\pi^{\frac{n_i-n_{i+2}}{2}}))^{\oplus 2}}$
as an $R$-module. 
\end{Theorem}

\begin{Remark} \label{Remark41}
\begin{rm}
(1) The statement (1) of Theorem \ref{AlgebraicStructureTheorem} implies the statement (2) of Theorem \ref{AlgebraicStructureTheorem}. 
We obviously obtain $n_0=n_1=...=n_{r-1}=\infty$, $n_r \in \ZZ_{\geq 0}$, $n_s=0$ from the descriptions of 
the higher Fitting ideals in (1). 
Since the cup product defines a non-degenerate skew-symmetric (alternating) pairing $(H^1_f)_{\rm tors} \times (H^1_f)_{\rm tors} \to F/R$, 
we can write $(H^1_f)_{\rm tors} \simeq (M')^{\oplus 2}$, using a certain $R$-module $M'$ by a well-known property 
of the pairing (see Lemma \ref{LemmaKu6-10-5} below).
Therefore, knowing the $i$-th Fitting ideals for all $i$ such that $r \leq i \leq s$ with $i \equiv r$ (mod 2) is enough to determine the structure of $(H^1_f)_{\rm tors}$.
We obtain the isomorphism in the statement (2) of Theorem \ref{AlgebraicStructureTheorem} from the description of the higher Fitting ideals in (1). 
We will prove the statement (1) in \S \ref{Subsection43}. 
\\
(2) For any positive integer $n$, since $H^0(k, T/\pi)=0$ by our assumption, 
$H^1_{f}(k, T/\pi^n)$ is the kernel of the multiplication by $\pi^n$ on $H^1_{f}(k, A)$. 
Thus we get the structure of $H^1_{f}(k, T/\pi^n)$ for all $n \geq 1$ as an $R$-module from Theorem \ref{AlgebraicStructureTheorem}.
\end{rm}
\end{Remark}

In the above Remark \ref{Remark41} (1), we used the following lemma, which is a well-known property of symplectic modules (see \cite{Tignol} Theorem 7.2 and Lemma 10.6 in \cite{Ku6}). 
Note that our skew-symmetric pairing is alternating since $p>2$.
This lemma will also be used later. 

\begin{Lemma} \label{LemmaKu6-10-5} 
Suppose that $M$ is a finitely generated torsion $R$-module on which 
an alternating non-degenerate pairing is defined. 
Then there is an $R$-module $M'$ such that we have an isomorphism $M \simeq (M')^{\oplus 2}$ 
of $R$-modules.
\end{Lemma}

 
\subsection{A key theorem for the structure of Selmer modules} \label{Subsection42}

In this subsection $N$ is any positive integer, and we use the notation $\R=R/(\pi^N)$, $\T=T/\pi^N$, etc., as in \S \ref{Section1}.
Suppose that $\F$ is a cartesian Selmer structure such that $H^1_{\F}(k_v, \T)$ is the exact annihilator of itself for all $v$. 
A typical example is $\F=\F[f](a)$ with some $a \in \N(\T)$ (see (\ref{selfduality})). 
We also note that if $\F$ satisfies this condition, then $\F(a)$ with some $a \in \N(\F)$ also satisfies this condition. 

In order to prove Theorem \ref{AlgebraicStructureTheorem}, we first prove the following theorem.
For an $\R$-module $M=\R^{\oplus r} \oplus M'$ such that $M'$ is a torsion $\R$-module of finite length, 
we call $r$ the $\R$-rank of $M$. 

\begin{Theorem} \label{KeyTheorem}
Let $\N(\F)$ be the set of squarefree products of primes in $P(\T) \setminus S(\F)$, including the unit ideal $(1)$. 
We assume that $H^1_{\F(n)}(k, \T)=0$ for some $n \in \N(\F)$, and fix such an $n$. \\
{\rm (I)} Suppose that $H^1_{\F}(k, \T)$ is not a torsion module as an $\R$-module. 
Then there are a prime $\ell \mid n$ and $e \in H^1_{\F}(k, \T)$ such that $\R e$ is a free $\R$-module of rank $1$, and  
$$H^1_{\F}(k, \T) \simeq \R e \oplus H^1_{\F(\ell)}(k, \T)$$
is an isomorphism.
Here, the right-hand side is regarded as a submodule of $H^1_{\F^{\ell}}(k, \T)$.
\\
{\rm (II)}  Suppose that $H^1_{\F}(k, \T)$ is a non-zero torsion $\R$-module. 
We write 
$\Ann_{\R}(H^1_{\F}(k, \T))=(\pi^{m})$ with some integer $m$ such that $0 < m < N$.
Then there are primes $\ell_1$, $\ell_2$ and $e_1$, $e_2 \in H^1_{\F}(k, \T)$ 
such that $\ell_1 \ell_2 \mid n$, $\R e_1 \simeq \R e_2 \simeq R/(\pi^m)$ are isomorphisms, and  
$$H^1_{\F}(k, \T) \simeq (\R/(\pi^{m}))e_1 \oplus (\R/(\pi^{m}))e_2 \oplus H^1_{\F(\ell_1\ell_2)}(k, \T)$$
is an isomorphism.
Here, the right-hand side is regarded as a submodule of $H^1_{\F^{\ell_1 \ell_2}}(k, \T)$
\end{Theorem}

\begin{proof}
For brevity of notation, we omit the coefficient $\T$ of the cohomology, and 
write $H^1_{\F}(k)$, $H^{1}_{f}(k_{\ell})$ for $H^1_{\F}(k,\T)$, $H^{1}_{f}(k_{\ell},\T)$, etc.

We denote by $\iota_{\ell}$ the natural homomorphism $H^1(k) \to H^1(k_{\ell})$. 
For $n \in \N$, using $\iota_{\ell}$ for $\ell \mid n$, we define $\iota_{n}$ to be the homomorphism 
$H^1(k) \to \oplus_{\ell \mid n}H^1(k_{\ell})$. 
We also write  $\iota_{n}$ for
its restrictions $H^1_{\F}(k) \to \oplus_{\ell \mid n} H^1_{f}(k_{\ell})$, etc.  
We use the following. 

\begin{Lemma} {\rm (Injectivity lemma)} \label{Injectivity lemma}
Suppose that $H^1_{\F(n)}(k)=0$. 
Then for any $d$ dividing $n$,  the natural map 
$$\iota_{n/d}:H^1_{\F(d)}(k) \to \bigoplus_{\ell \mid \frac{n}{d}}H^1_{f}(k_{\ell})$$
is injective. 
\end{Lemma}

\noindent {\it Proof of the injectivity lemma}. 
This is trivial because the kernel of the above map is in $H^1_{\F(n)}(k)=0$ since  $H^1_{f}(k_{\ell})= H^1(k_{\ell})/ H^1_{\rm tr}(k_{\ell})$.

\vspace{5mm}

For any $\ell \in \PP$, we fix (compatible) generators of $H^1_{f}(k_{\ell})$ and $H^1_{/f}(k_{\ell})$, and identify them with $R/(\pi^N)$, namely we fix (compatible) isomorphisms: $H^1_{f}(k_{\ell}) \simeq R/(\pi^N)$ and $H^1_{/f}(k_{\ell}) \simeq R/(\pi^N)=\R$.

We first assume that $H^1_{\F}(k)$ is not a torsion $\R$-module. 
Consider $(\iota_{n})^{*}: \bigoplus_{\ell \mid n}H^1_{/f}(k_{\ell}) \to H^1_{\F}(k)^{\vee}$, which is the dual of $\iota_{n}$.
We know that this is surjective, by applying the injectivity lemma to the case $d=1$. 
Therefore, there is a prime $\ell$ dividing $n$ such that 
$(\iota_{\ell})^{*}: H^1_{/f}(k_{\ell}) \to H^1_{\F}(k)^{\vee}$ is injective. 
We put $e^{*}=(\iota_{\ell})^{*}(1)$, and write $A^{*}$ for the $R$-module generated by $e^{*}$. 
We note that $\R e^{*}$ is free of rank $1$ over $\R$.
Since  the cokernel of $(\iota_{\ell})^{*}$ is isomorphic to $H^1_{\F_\ell}(k)^{\vee}$, choosing an $\R$-submodule $B^{*}$ of $H^1_{\F}(k)^{\vee}$, which is naturally isomorphic to $H^1_{\F_\ell}(k)^{\vee}$, we can decompose $H^1_{\F}(k)^{\vee}$ as $H^1_{\F}(k)^{\vee}=A^{*} \oplus B^{*}$.
Let $A$ be the dual of $A^{*}$, and  $e \in A$ the dual of $e^{*}$.
Then $A=\R e$ is a free $\R$-module of rank $1$, and 
$e$ goes to $1$ under the homomorphism $H^1_{\F}(k) \to H^1_f(k_{\ell}) \simeq R/(\pi^{N})$. 
Since $A \cap H^1_{\F_\ell}(k)=0$, we get
$$
H^1_{\F}(k)=A \oplus H^1_{\F_\ell}(k), \ \ A = (R/(\pi^{N})) e.
$$

Consider the exact sequence
$$0 \to H^1_{\F}(k) \to H^1_{\F^{\ell}}(k) \to H^1_{/f}(k_{\ell}) \stackrel{(\iota_{\ell})^{*}}{\longrightarrow} H^1_{\F}(k)^{\vee} .$$
Since $(\iota_{\ell})^{*}$ is injective, we have $H^1_{\F}(k) = H^1_{\F^{\ell}}(k)$. 
Therefore, the kernel of $H^1_{\F^{\ell}}(k) \to H^1_{/{\rm tr}}(k_{\ell})=H^1_{f}(k_{\ell})$ coincides with the kernel of $H^1_{\F}(k) \to H^1_{f}(k_{\ell})$. 
This means that $H^1_{\F_{\ell}}(k) = H^1_{\F(\ell)}(k)$, which completes the proof of (I). 

\vspace{5mm}

Next, we assume that $H^1_{\F}(k)$ is a torsion $\R$-module, and prove (II). 
Suppose that $\Ann_{\R}(H^1_{\F}(k))=(\pi^m)$.

For any $R$-module $M$, we write $\gen_{R} M$ for the minimal number of generators of $M$ as an $R$-module. 

By Lemma \ref{LemmaKu6-10-5}, we know that $\gen_{\R}H^1_{\F}(k)$ is even. 
Consider $(\iota_{n})^{*}: \bigoplus_{\ell_1 \mid n}H^1_{/f}(k_{\ell_1}) \to H^1_{\F}(k)^{\vee}$, as we did when we proved (I). 
Since this is surjective by Lemma \ref{Injectivity lemma}, there is a prime $\ell_1$ dividing $n$ such that the image of $1$ under 
$(\iota_{\ell_1})^{*}: H^1_{/f}(k_{\ell_1})\simeq R/(\pi^N) \to H^1_{\F}(k)^{\vee}$ satisfies $\langle (\iota_{\ell_1})^{*}(1) \rangle \simeq R/(\pi^m)$. 
We put $e_1^{*}=(\iota_{\ell_1})^{*}(1)$,  and write $A^{*} \simeq \R/(\pi^m)$ for the $R$-module generated by $e_1^{*}$. 
Then, since  $\Ann_{\R}(H^1_{\F})=(\pi^m)$ and the cokernel of $(\iota_{\ell_1})^{*}$ is isomorphic to $H^1_{\F_{\ell_1}}(k)^{\vee}$,
we can decompose $H^1_{\F}(k)^{\vee}$ as $H^1_{\F}(k)^{\vee}=A^{*} \oplus B^{*}$ with some $R$-module $B^{*}$ which is naturally 
isomorphic to $H^1_{\F_{\ell_1}}(k)^{\vee}$. 
Let $A$ be the dual of $A^{*}$, and  $e_1 \in A$ the dual of $e_1^{*}$. 
Then, $A \simeq (\R/(\pi^{m}))$, $A \cap H^1_{\F_{\ell_1}}(k)=0$, and we have 
\begin{equation} \label{KeyTheoremEq1}
H^1_{\F}(k)=A \oplus H^1_{\F_{\ell_1}}(k), \ \ A = (\R/(\pi^{m})) e_{1}.
\end{equation}
Since $(\iota_{\ell_1})^{*}(1)=e_1^{*}$, concerning the natural map $\iota_{\ell_1}: H^1_{\F}(k) \to H^1_{f}(k_{\ell_1}) \simeq R/(\pi^{N})$,
we have $\iota_{\ell_1}(e_1)=\pi^{N-m} \in \R=R/(\pi^{N}) \simeq  H^1_{f}(k_{\ell_1})$.

\begin{Lemma} \label{L1}
The $\R$-rank of $H^1_{\F(\ell_1)}(k)$ is $1$. 
There exist $\ell_2$ dividing $n/\ell_1$ and 
$e_{2}' \in H^1_{\F(\ell_1)}(k)$ such that $\R e_2'$ is a free $\R$-module of rank $1$ and 
$$H^1_{\F(\ell_1)}(k) \simeq \R e_2' \oplus H^1_{\F(\ell_1\ell_2)}(k)$$
is an isomorphism. 
In particular, $H^1_{\F(\ell_1\ell_2)}(k)$ is an $\R$-torsion module. 
\end{Lemma}

\begin{proof}
Consider the exact sequence
$$0 \to H^1_{\F}(k) \to H^1_{\F^{\ell_1}}(k) \to H^1_{/f}(k_{\ell_1}) \to H^1_{\F}(k)^{\vee} 
\stackrel{(\iota_{\ell_1})^{*}}{\longrightarrow} H^1_{\F_{\ell_1}}(k)^\vee \to 0.$$
Since the image of  $(\iota_{\ell_1})^{*}$ is $A^{*} \simeq R/(\pi^m)$, the above exact sequence yields 
an exact sequence
\begin{equation} \label{KeyTheoremEq2}
0 \to H^1_{\F}(k) \to H^1_{\F^{\ell_1}}(k) \to R/(\pi^{N-m})  \to 0.
\end{equation}
Also, considering the same exact sequence for $T/\pi$, we have an isomorphism 
$H^1_{\F}(k, T/\pi) \simeq H^1_{\F^{\ell_1}}(k,T/\pi)$ since $H^1_{/f}(k_{\ell_1},T/\pi) \to H^1_{\F}(k,T/\pi)^{\vee}$ is injective.  
Since $H^1_{\F}(k, T/\pi)$ coincides with  the $\pi$-torsion subgroup $H^1_{\F}(k)[\pi]$ of $H^1_{\F}(k)$ 
and the same statement holds for $H^1_{\F^{\ell_1}}(k)$,
we have $\dim H^1_{\F}(k)[\pi] =\dim H^1_{\F^{\ell_1}}(k)[\pi]$. 

Next, we consider the exact sequence 
\begin{equation} \label{sequence100}
0 \to H^1_{\F(\ell_1)}(k) \to H^1_{\F^{\ell_1}}(k) \to H^1(k_{\ell_1})/H^1_{\rm tr}(k_{\ell_1})=
H^1_{f}(k_{\ell_1}).
\end{equation}

Since $\iota_{\ell_1}(\pi^{m-1}e_1)=\pi^{N-1} \in R/(\pi^{N}) \simeq  H^1_{f}(k_{\ell_1})$, 
the map $H^1_{\F^{\ell_1}}(k)[\pi] \to H^1_{f}(k_{\ell_1})[\pi]$ is surjective, and 
$$\dim H^1_{\F(\ell_1)}(k)[\pi] =\dim H^1_{\F^{\ell_1}}(k)[\pi]-1=\dim H^1_{\F}(k)[\pi]-1.$$
This shows that $\dim H^1_{\F(\ell_1)}(k)[\pi]=\gen_{\R} H^1_{\F(\ell_1)}(k)$ is odd since 
$\dim H^1_{\F}(k)[\pi]=\gen_{\R} H^1_{\F}(k)$ is even by Lemma \ref{LemmaKu6-10-5}. 
It follows from the same lemma that $H^1_{\F(\ell_1)}(k)$ is not a torsion $\R$-module. 
We will apply Theorem \ref{KeyTheorem} (I) with $\F=\F(\ell_1)$. 
Then we can take $\{\delta_{m}^b\}$ for $\F(\ell_1)$ to be $\{\delta_{\ell_1m}^b\}$ for $\F$. 
Therefore, $n$ in Theorem \ref{KeyTheorem} (I) for $\F(\ell_1)$ can be taken to be $n/\ell_1$. 
Applying Theorem \ref{KeyTheorem} (I) to the case where $\F$ is $\F(\ell_1)$, we can take $\ell_2$ dividing 
$n/\ell_1$ and $e_{2}' \in H^1_{\F(\ell_1)}(k)$ such that $\R e_2'$ is a free $\R$-module of rank $1$ and 
$$H^1_{\F(\ell_1)}(k) \simeq \R e_2' \oplus H^1_{\F(\ell_1\ell_2)}(k)$$
is an isomorphism.
By the exact sequence (\ref{KeyTheoremEq2}), the $\R$-rank of $H^1_{\F^{\ell_1}}(k)$ is $\leq 1$, which implies that 
the $\R$-rank of $H^1_{\F(\ell_1)}(k)$ is also $\leq 1$.
Thus, it has to be $1$, and $H^1_{\F(\ell_1\ell_2)}(k)$ is a torsion $\R$-module. 
\end{proof}


\begin{Lemma} \label{L2}
{\rm (i)} We have 
$H^1_{\F^{\ell_1}}(k)=(R/(\pi^{m})) e_{1} \oplus H^1_{\F(\ell_1)}(k)$.\\
{\rm (ii)} Put $e_2=\pi^{N-m}e_{2}'$. 
Then $e_2$ is in $H^1_{\F_{\ell_1}}(k)$, $\R e_2$ is isomorphic to $R/(\pi^m)$, and there is an $\R$-submodule $M$ of $H^1_{\F_{\ell_1}}(k)$ such that  
$$H^1_{\F_{\ell_1}}(k) = R/(\pi^{m}) e_{2} \oplus M, \ \ \ M \simeq H^1_{\F(\ell_1\ell_2)}(k).$$
\end{Lemma}

\noindent {\it Proof of} (i). 
We first compute the length of $H^1_{\F^{\ell_1}}(k)$. 
Consider the injection
$$H^1_{\F(\ell_1)}(k)/ H^1_{\F_{\ell_1}}(k) \hookrightarrow H^1_{\F^{\ell_1}}(k)/ H^1_{\F}(k) \simeq R/(\pi^{N-m})$$
where the last isomorphism is obtained from the exact sequence (\ref{KeyTheoremEq2}).
Since $e_{2}' \in H^1_{\F(\ell_1)}(k)$ generates a module which is isomorphic to $\R = R/(\pi^{N})$ and $\pi^{m}H^1_{\F_{\ell_1}}(k)=0$, we get
$\length H^1_{\F(\ell_1)}(k)/ H^1_{\F_{\ell_1}}(k) \geq N-m$. 
This shows that the above injection is bijective, and 
\begin{equation} \label{KeyTheoremEq3}
\length H^1_{\F(\ell_1)}(k)/ H^1_{\F_{\ell_1}}(k) = N-m.
\end{equation} 
Using (\ref{KeyTheoremEq2}), (\ref{KeyTheoremEq1}), (\ref{KeyTheoremEq3}) in this order, we get  
\begin{eqnarray} \label{KeyTheoremEq4}
\length H^1_{\F^{\ell_1}}(k)& = & \length H^1_{\F}(k) + N-m =\length H^1_{\F_{\ell_1}}(k)+m+N-m  \nonumber \\ 
&=& \length H^1_{\F(\ell_1)}(k)-(N-m)+N =\length H^1_{\F(\ell_1)}(k)+m \nonumber \\
&&
\end{eqnarray}
On the other hand, from the exact sequence (\ref{sequence100}) and $\iota_{\ell_1}(e_1)=\pi^{N-m}$ we have 
$R/(\pi^{m}) e_{1} \cap H^1_{\F(\ell_1)}(k)=0$.
Therefore, using (\ref{KeyTheoremEq4}), we know that the inclusion $(R/(\pi^{m})) e_{1} \oplus H^1_{\F(\ell_1)}(k) \subset H^1_{\F^{\ell_1}}(k)$ has to be an equality, comparing the lengths of both sides. 
This completes the proof of Lemma \ref{L2} (i). 

\noindent {\it Proof of} (ii).  
In the proof of Lemma \ref{L2} (i), we showed that $H^1_{\F(\ell_1)}(k)/ H^1_{\F_{\ell_1}}(k) \simeq R/(\pi^{N-m})$ and 
it is generated by the image of $e_{2}'$. 
Therefore, $e_2$ is in $H^1_{\F_{\ell_1}}(k)$. 
Since $\R e_{2}'$ is a free $\R$-module of rank $1$, we get $\R e_{2} \simeq R/(\pi^m)$. 

Since $H^1_{\F_{\ell_1}}(k)$ is an $R/(\pi^{m})$-module, we can decompose $H^1_{\F_{\ell_1}}(k)$ as 
$H^1_{\F_{\ell_1}}(k) \simeq R/(\pi^{m}) e_{2} \oplus M$ with a certain $\R$-submodule $M$ of $H^1_{\F_{\ell_1}}(k)$. 
We regard $M$ as a submodule of $H^1_{\F(\ell_1)}(k)$. 
Since $\R e_{2}' \cap H^1_{\F_{\ell_1}}(k)=\R e_2$, we have
$\R e_{2}' \cap M = \R e_2 \cap M=0$ in $H^1_{\F(\ell_1)}(k)$.
Therefore, we get $H^1_{\F(\ell_1)}(k)=R/(\pi^{N}) e_{2}' \oplus M$, considering the lengths of both sides. 
Comparing the above equality and Lemma \ref{L1}, we get an isomorphism $M \simeq H^1_{\F(\ell_1\ell_2)}(k)$. 
This completes the proof of Lemma \ref{L2} (ii). 
\qed

\vspace{5mm}

\noindent {\it Proof of Theorem \ref{KeyTheorem}} (II).  
By (\ref{KeyTheoremEq1}) and Lemma \ref{L2} (ii), we obtain
\begin{eqnarray*}
H^1_{\F}(k)&=&(R/(\pi^{m})) e_{1} \oplus H^1_{\F_{\ell_1}}(k) \\
& \simeq & (R/(\pi^{m})) e_{1} \oplus (R/(\pi^{m})) e_{2} \oplus H^1_{\F(\ell_1\ell_2)}(k).
\end{eqnarray*} 
This completes the proof. 
\end{proof}

\subsection{Proof of Theorem \ref{AlgebraicStructureTheorem}} \label{Subsection43}

As we explained in Remark \ref{Remark41} (1), it suffices to prove Theorem \ref{AlgebraicStructureTheorem} (1). 
We first need the following easy lemma. 

\begin{Lemma} \label{Lemma431}
For a commutative ring $R$ and a finitely presented $R$-module $M$, 
suppose that we have an exact sequence 
$$M_1 \stackrel{f}{\longrightarrow} M \stackrel{g}{\longrightarrow} M_2 \to 0$$ 
of finitely generated $R$-modules where $M_1$ is generated by $m$ elements.
Then we have 
$$ \Fitt_{R,m}(M) \supset \Fitt_{R,0}(M_{2}).$$
\end{Lemma}

\begin{proof} 
Suppose that $\{e_1,...,e_m\}$ is a generating set of $M_1$, and 
put $u_{i}=f(e_{i})$ for $i=1$,...,$m$. 
Let $\{u_1,...,u_{m+s}\}$ be a generating set of $M$ such that 
$\{g(u_{m+1}),...,g(u_{m+s})\}$ is a generator of $M_2$. 
Suppose that $\Sigma_{i=1}^{m+s} a_{ij} u_{i}=0$ for $j=1$,...,$q$ are relations of $M$.  
Then $\Sigma_{i=m+1}^{m+s} a_{ij} g(u_{i})=0$ for $j=1$,...,$q$ are relations of $M_2$.
This implies the conclusion by the definitions of higher Fitting ideals. 
\end{proof}

We go back to the situation of Theorem \ref{AlgebraicStructureTheorem}.
Applying Lemma \ref{Lemma431}, we get the following lemma.

\begin{Lemma} \label{Lemma432}
Suppose that $d$ is in $\N(\T)$, and put $i=\nu(d)$. 
Then we have $\delta_{d}^b \in \Fitt_{\R, i} H^1_{f}(k, \T)$.
\end{Lemma}

\begin{proof}
Applying Lemma \ref{Lemma431} to the exact sequence 
$$\R^{\oplus i} \simeq \bigoplus_{\ell \mid d} H^1_{f}(k_{\ell}, \T)^{\vee} \to H^1_{f}(k, \T)^{\vee} 
\to H^{1}_{f_{d}}(k, \T)^{\vee} \to 0,$$ 
we get $\Fitt_{\R, 0}(H^{1}_{f_{d}}(k, \T)^{\vee}) \subset \Fitt_{\R, i}(H^{1}_{f}(k, \T)^{\vee})$.
Since $H^{1}_{f(d)}(k, \T)^{\vee} \to H^{1}_{f_{d}}(k, \T)^{\vee}$ is surjective, 
$\Fitt_{\R, 0}(H^{1}_{f(d)}(k, \T)^{\vee})$ is also contained in $\Fitt_{\R, i}(H^{1}_{f}(k, \T)^{\vee})$. 
Since $R$ is a discrete valuation ring, $\Fitt_{\R, 0}(H^{1}_{f(d)}(k, \T)^{\vee})=
\Fitt_{\R, 0}(H^{1}_{f(d)}(k, \T))$, and it is generated by $\delta_{d}^b$ by \cite{Sa2021} Theorem 5.8 (i).
This implies the conclusion. 
 \end{proof}

Lemma \ref{Lemma432} shows that 
$$\Fitt_{\R,i} H^1_{f}(k, \T) \supset (\{\delta_d^b \mid \ \mbox{$d \in \N(\T)$ is a divisor of $n$ with $\nu(d)=i$} \}).$$
Therefore, it is enough to show the opposite inclusion.

We again note that we can apply Theorem \ref{KeyTheorem} to $\F=\F[f](a)$ with any  $a \in \N(\T)$.   
Suppose that $a \in \N(\T)$ and $c$ is also an ideal in $\N(\T)$ which is prime to $a$. 
Then it is clear that $H^1_{f(a)(c)}(k, \T)=H^1_{f(ac)}(k, \T)$ and its initial Fitting ideal is generated by 
$\delta_{ac}^b$ by\cite{Sa2021} Theorem 5.8 (i).
Noting this and applying Theorem \ref{KeyTheorem} (I) repeatedly, we find $\ell_{1}$,...,$\ell_{r}$ such that 
$a= \ell_{1}\cdot...\cdot \ell_{r}$ divides $n$, and $H^1_{f(a)}(k, \T)$ is isomorphic to 
$(H^1_{f})_{\rm tors}$. 
This shows that 
$$\Fitt_{\R,r} H^1_{f}(k,\T)=\Fitt_{\R,0} H^1_{f(a)}(k, \T) =(\delta_{a}^b)$$
by \cite{Sa2021} Theorem 5.8 (i).
This implies the opposite inclusion on $\Fitt_{\R,i} H^1_{f}(k, \T)$ for $i=r$. 

If $r=s$, then $H^1_{f(a)}(k, \T)=0$, so $\delta_d^b$ is a unit. 
As $a$ divides $n$, the minimality of $n$ gives $a=n$, whence $\nu(n)=r=s$.
When  $r<s$, we apply Theorem \ref{KeyTheorem} (II) to $H^1_{f(a)}(k, \T)$, and find 
$\ell_{r+1}^{(1)}$, $\ell_{r+1}^{(2)}$ such that 
$a_1=a\ell_{r+1}^{(1)}\ell_{r+1}^{(2)}$ divides $n$ and 
$$H^1_{f(a)}(k, \T) \simeq (\R/(\pi^m))^{\oplus 2} \oplus H^1_{f(a_1)}(k, \T)$$ 
is an isomorphism where $\Ann_{\R}(H^1_{f(a)}(k, \T)) = (\pi^m)$. 
Therefore, we have 
$$\Fitt_{\R,r+2} H^1_{f}(k,\T)=\Fitt_{\R,0} H^1_{f(a_1)}(k, \T) =(\delta_{a_1}^b).$$
Thus we get the opposite inclusion for $i=r+2$.
Now we will apply Theorem \ref{KeyTheorem} (II) repeatedly in the same manner. 
For $1 \leq j \leq (s-r)/2$, we can take $\ell_{r+1}^{(1)}$, $\ell_{r+1}^{(2)}$,...,$\ell_{r+j}^{(1)}$, $\ell_{r+j}^{(2)}$ such that 
$a_j=a\ell_{r+1}^{(1)}\ell_{r+1}^{(2)}\cdot...\cdot\ell_{r+j}^{(1)}\ell_{r+j}^{(2)}$ divides $n$, 
and 
$$\Fitt_{\R,r+2j} H^1_{f}(k,\T)=\Fitt_{\R,0} H^1_{f(a_j)}(k, \T) =(\delta_{a_j}^b).$$
Since $\nu(a_j)=r+2j$, this proves the opposite inclusion for $i=r+2j$. 

Put $a''=a_{\frac{s-r}{2}}$. 
Then the above equality in the case $r+2j=s$ shows that $\pi$ does not divide $\delta_{a''}^b$ 
since $\Fitt_{\R,s} H^1_{f}(k,\T)=\R$.
Noting that $a''$ is a divisor of $n$, we know that $n=a''$ from our assumption on $n$.
Therefore, $\nu(n)=\nu(a'')=s$. 
This completes the proof of Theorem \ref{AlgebraicStructureTheorem}.

\vfill
{\footnotesize
\noindent\textsc{Masato Kurihara}\\
Department of Mathematics, Keio University, Yokohama, Japan\\
\textit{E-mail address}: \texttt{kurihara@math.keio.ac.jp}

\medskip
\noindent\textsc{Ryotaro Sakamoto}\\
Department of Mathematics, University of Tsukuba, Tsukuba, Japan\\
\textit{E-mail address}: \texttt{rsakamoto@math.tsukuba.ac.jp}
\par}
\end{document}